\documentclass[11pt,a4paper]{article}
\usepackage[T1]{fontenc}
\usepackage{lmodern}
\usepackage[margin=2.54cm]{geometry}
\usepackage{amsmath,amssymb,amsthm,booktabs,indentfirst}
\usepackage{microtype,tikz,placeins,float,needspace}
\usepackage[font=small,labelfont=bf]{caption}
\usepackage[numbers,sort&compress]{natbib}
\usepackage[hidelinks]{hyperref}
\hypersetup{pdftitle={Independence and dissociation in triangle-free subcubic graphs},
 pdfauthor={Pingshan Li, Min Xu}}
\newtheorem{theorem}{Theorem}[section]
\newtheorem{proposition}[theorem]{Proposition}
\newtheorem{lemma}[theorem]{Lemma}
\newtheorem{corollary}[theorem]{Corollary}
\newtheorem*{conjecture}{Conjecture}
\newcommand{\QQ}{\mathcal{Q}}
\newcommand{\LL}{\mathcal{L}}
\newcommand{\BB}{\mathcal{B}}
\newcommand{\E}{\mathbb{E}}
\newcommand{\odd}{\tau_{\mathrm{odd}}}
\DeclareMathOperator{\diss}{diss}
\definecolor{ink}{HTML}{172B40}
\definecolor{teal}{HTML}{006D71}
\definecolor{copper}{HTML}{953F19}
\newcommand{\vtx}[1]{\filldraw[fill=white,draw=ink,line width=.88pt] (#1) circle (2.5pt);}
\newcommand{\sel}[1]{\filldraw[fill=teal,draw=teal] (#1) circle (2.65pt);}
\tikzset{base/.style={draw=ink,line width=.85pt},
 chosen/.style={draw=teal,line width=1.75pt},
 special/.style={draw=copper,line width=1.45pt}}

\begin{document}
\title{\bfseries Independence and dissociation\\in triangle-free subcubic graphs\thanks{This research was supported by the National Natural Science Foundation of China (12301453), the Beijing Natural Science Foundation (1252010), and the Project of the Scientific Research Fund of the Hunan Provincial Science and Technology Department (2018WK4006).}}
\author{Pingshan Li$^{\mathrm{a,b}}$,,\quad
 Min Xu$^{\mathrm{c,d}}$\thanks{Corresponding author.\newline
 \emph{E-mail addresses}\quad \texttt{lips@xtu.edu.cn} (P. Li),
 \texttt{xum@bnu.edu.cn} (M.~Xu).}\\[6pt]
 \footnotesize $^{\mathrm a}$School of Mathematics and Computational Science, Xiangtan University,\\[-3pt]
 \footnotesize Xiangtan, Hunan 411105, PR China\\
 \footnotesize $^{\mathrm b}$Key Laboratory of Intelligent Computing and Information Processing, Ministry of Education,\\[-3pt]
 \footnotesize Xiangtan University, Xiangtan, Hunan 411105, PR China\\
 \footnotesize $^{\mathrm c}$School of Mathematical Sciences, Beijing Normal University, Beijing 100875, PR China\\
 \footnotesize $^{\mathrm d}$Laboratory of Mathematics and Complex Systems, Ministry of Education, Beijing 100875, PR China}
\date{}
\maketitle
\begin{abstract}
The independence number $\alpha(G)$ and the dissociation number $\diss(G)$ of a graph $G$ are the maximum orders of induced subgraphs of maximum degree at most $0$ and $1$, respectively.
Bock, Pardey, Penso and Rautenbach proved that $\alpha(G)\ge\frac58\diss(G)-\frac14$ for every connected subcubic bipartite graph $G$ and conjectured that the bound extends to connected triangle-free subcubic graphs.
We disprove the conjecture, determine the unique smallest counterexample, and prove that every connected triangle-free subcubic graph $G$ satisfies
\[
 \alpha(G)\ge\frac7{12}\diss(G)-\frac16.
\]
No larger coefficient is possible with an additive constant independent of $G$. For the coefficient $7/12$, the constant $1/6$ is best possible.
We characterize all graphs attaining equality by a construction from oriented trees. Each such graph has a unique maximum dissociation set and is obtained by joining $t$ pairs of $5$-cycles and $3t+1$ copies of $K_2$ by bridges, for some integer $t\ge0$.
The proof uses an independence bound for connected graphs with a prescribed family of edge-disjoint $4$-cycles. Equality in this auxiliary bound forces a partition into copies of $K_4$.
\medskip

\noindent\textit{Keywords}\quad dissociation number, independence number, triangle-free graph, subcubic graph, odd cycle transversal
\end{abstract}

\section{Introduction}\label{section1}
All graphs are finite, simple and undirected unless otherwise specified. We use the terminology of Bondy and Murty~\cite{bondy2008}. A graph is \emph{subcubic} if its maximum degree is at most three.
A \emph{dissociation set} in a graph $G$ is a set $D\subseteq V(G)$ such that $G[D]$ has maximum degree at most one. We write $\alpha(G)$ and $\diss(G)$ for the maximum cardinalities of an independent set and a dissociation set in $G$, respectively.

Computing $\diss(G)$ is NP-hard even for bipartite graphs~\cite{yannakakis1981} and for planar line graphs of planar bipartite graphs~\cite{ORLOVICH2011}. A set meets every path on three vertices if and only if its complement is a dissociation set. Thus the minimum size of a $3$-path vertex cover is $|V(G)|-\diss(G)$. Related work includes bounds on these parameters~\cite{bock20231,BRESAR2011,BRESAR2013}, exact algorithms~\cite{KARDOS2011}, and results on the number of maximum dissociation sets~\cite{tu2021,TU2022}.

For a maximum dissociation set $D$, each component of $G[D]$ is an isolated vertex or a single edge. Choosing one vertex from each component gives an independent set of size at least $|D|/2$. Hence $\alpha(G)\ge\frac12\diss(G)$. Although this inequality is elementary, deciding whether a given graph attains equality is NP-hard~\cite{BOCK2022}.

The coefficient $1/2$ can be improved under suitable degree restrictions. For example, Bock et~al.~\cite{bock2023} proved the first two of the following bounds for cubic graphs $G$ of order $n$.
\begin{equation*}
\alpha(G)\ge
\begin{cases}
 \frac35\diss(G) & \text{if $G$ is connected and distinct from $K_4$,}\\[3pt]
 \frac58\diss(G) & \text{if $G$ is triangle-free,}\\[3pt]
 \frac{33}{52}\diss(G)-\frac1{13} & \text{if $G$ is connected and triangle-free,}\\[3pt]
 \frac9{14}\diss(G) & \text{if $G$ is triangle-free and is either planar}\\[-1pt]
 & \text{or $2$-connected of order at least $23$.}
\end{cases}
\tag{$*$}\label{bounds}
\end{equation*}
They also characterized the graphs attaining equality in the first bound. Their proof yields $n\ge 3\diss(G)-2\alpha(G)$ for cubic graphs. Combining this inequality with Staton's bound $\alpha(G)\ge5n/14$ (see~\cite[Theorem~1]{wc2020}) gives the second bound. The third and fourth follow in the same way from $\alpha(G)\ge11n/30-2/15$~\cite{kf1995} and $\alpha(G)\ge3n/8$~\cite{cc2006,wc2020}, respectively, under the stated hypotheses. By Theorem~11 of~\cite{wc2020}, the third bound improves to $\alpha(G)\ge\frac{33}{52}\diss(G)-\frac1{26}$ with the possible exception of two graphs of order~$14$.

The second bound in~\eqref{bounds} holds for every triangle-free cubic graph. Can we retain the coefficient $5/8$, up to an additive constant, for all connected triangle-free subcubic graphs? More generally, how large can $a$ be in a bound of the form $\alpha(G)\ge a\,\diss(G)-b$ for this class, where $b$ is independent of $G$?

For $a=5/8$, taking $G=K_2$ shows that $b\ge1/4$ is necessary. Bock et al.~\cite{bock2023} proved that every connected subcubic bipartite graph $G$ satisfies
\begin{equation}\label{eq:conj}
 \alpha(G)\ge\tfrac58\diss(G)-\tfrac14.
\end{equation}
Thus~\eqref{eq:conj} holds for every connected triangle-free subcubic graph that is either cubic or bipartite. They proposed the following extension (Conjecture~5 in the preprint version of~\cite{bock2023}).

\begin{conjecture}
Every connected triangle-free subcubic graph satisfies~\eqref{eq:conj}.
\end{conjecture}

In this paper, we disprove this conjecture. Attaching a pendant path of length two to each of two nonadjacent vertices of a $5$-cycle gives the unique smallest counterexample $F$ (Proposition~\ref{prop:nine}). Since $\alpha(F)=4$ and $\diss(F)=7$, the bound fails by just $1/8$. For $F$ alone, increasing $b$ to $3/8$ would suffice.

To see why no fixed increase in $b$ works in general, take two copies of $F$ and in each mark the common neighbor of the two vertices of degree three. Joining the marked vertices by an edge gives $G_1$. In Proposition~\ref{prop:sharp} we extend this construction to a chain of $t$ pairs of pentagons. The resulting cactus $G_t$ has $\diss(G_t)=12t+2$ and $\alpha(G_t)=7t+1$. Thus $G_t$ violates~\eqref{eq:conj} by $t/2$. Moreover, $\alpha(G_t)/\diss(G_t)$ tends to $7/12$, so $a\le7/12$. Our first theorem shows that $a=7/12$ is attainable and determines the smallest $b$ for this value of $a$.

\begin{theorem}\label{thm:main}
If $G$ is a connected triangle-free subcubic graph, then
\begin{equation}\label{eq:sharp}
 \alpha(G)\ge \frac7{12}\diss(G)-\frac16.
\end{equation}
If $\alpha(G)\ge a\,\diss(G)-b$ holds for all such graphs and fixed real numbers $a,b$, then $a\le7/12$. If $a=7/12$, then $b\ge1/6$.
\end{theorem}

Each $G_t$ attains equality in~\eqref{eq:sharp}. How much of its structure does equality force?

\needspace{15\baselineskip}
Our second theorem shows that the pentagons must occur in pairs, but the pairs need not form a chain. A \emph{pair of pentagons} consists of two disjoint $5$-cycles $x_iw_iy_ib_ia_ix_i$ $(i=1,2)$ joined by the edge $w_1w_2$ (Figure~\ref{fig:pair}). Call $x_1,y_1,x_2,y_2$ the \emph{attachment vertices} of the pair.

\begingroup
\setlength{\intextsep}{6pt}
\captionsetup[figure]{skip=5pt}
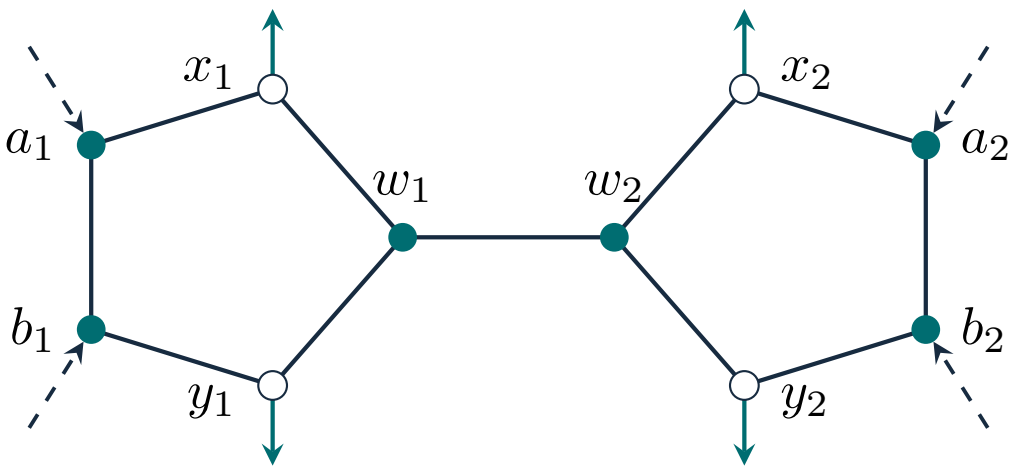
\begin{figure}[H]
\centering
\begin{tikzpicture}[x=1cm,y=1cm,edge/.style={ink,line width=.8pt},
  point/.style={draw=teal,fill=teal,circle,inner sep=0pt,minimum size=4.7pt,line width=.7pt},
  jointnode/.style={draw=ink,fill=white,circle,inner sep=0pt,minimum size=5.4pt},font=\small]
\foreach \i/\k in {1/-1,2/1}{
 \coordinate (w\i) at (\k*.70,0);
 \coordinate (x\i) at (\k*1.56,.98);
 \coordinate (y\i) at (\k*1.56,-.98);
 \coordinate (a\i) at (\k*2.76,.61);
 \coordinate (b\i) at (\k*2.76,-.61);
 \draw[edge] (w\i)--(x\i)--(a\i)--(b\i)--(y\i)--cycle;
 \draw[teal,->,>=stealth,line width=.8pt] (x\i)--++(0,.53);
 \draw[teal,->,>=stealth,line width=.8pt] (y\i)--++(0,-.53);
 \draw[ink,->,>=stealth,dashed,shorten >=2.7pt,line width=.72pt] (\k*3.17,1.26)--(a\i);
 \draw[ink,->,>=stealth,dashed,shorten >=2.7pt,line width=.72pt] (\k*3.17,-1.26)--(b\i);
}
\draw[edge] (w1)--(w2);
\foreach \i/\side in {1/left,2/right}{
 \node[point,label=above:$w_{\i}$] at (w\i) {};
 \foreach \s in {a,b}{\node[point,label=\side:$\s_{\i}$] at (\s\i) {};}
 \node[jointnode,label={[yshift=3pt]\side:$x_{\i}$}] at (x\i) {};
 \node[jointnode,label={[yshift=-3pt]\side:$y_{\i}$}] at (y\i) {};
}
\end{tikzpicture}
\caption{A pair of pentagons in the construction of $\mathcal E$. Solid arrows indicate the four required outgoing edges. Dashed arrows indicate the possible incoming edges. The filled vertices belong to the maximum dissociation set.}
\label{fig:pair}
\end{figure}

To construct the family $\mathcal E$, take an oriented tree $T$ in which each vertex has indegree at most four and outdegree either four or zero. Replace each vertex of outdegree four by a pair of pentagons as Figure \ref{fig:pair} and each sink (i.e., a vertex of outdegree zero) by a copy of $K_2$, using pairwise vertex-disjoint copies throughout. For each vertex $u$ of outdegree four, assign the four arcs leaving $u$ bijectively to the attachment vertices $x_1,y_1,x_2,y_2$ of the corresponding pair of pentagons, and assign the arcs entering $u$ injectively to the vertices $a_1,b_1,a_2,b_2$ of the same pair. For each sink $v$, assign each arc entering $v$ to either endpoint of the corresponding copy of $K_2$, with at most two arcs assigned to each endpoint. All these assignments may be chosen arbitrarily subject to the above restrictions. For each arc $u\to v$ of $T$, add an edge joining the two vertices assigned to it in the pieces corresponding to $u$ and $v$, respectively. Finally, forget the directions. The one-vertex tree gives $K_2$. Figure~\ref{fig:family-E} illustrates the construction.

\begin{figure}[H]
\centering
\resizebox{.96\linewidth}{!}{%
\begin{tikzpicture}[x=1cm,y=1cm,font=\small,line cap=round,line join=round]
\definecolor{ink}{HTML}{172B40}
\definecolor{teal}{HTML}{006D71}
\definecolor{copper}{HTML}{A3481E}
\tikzset{
  every node/.style={text=ink,inner sep=1.6pt},
  block/.style={draw=ink,line width=.9pt},
  link/.style={draw=copper,line width=1.18pt},
  arcT/.style={link,->,>=stealth,shorten >=1pt},
  branch/.style={circle,fill=ink,text=white,inner sep=0pt,minimum size=16pt,font=\normalsize},
  full/.style={circle,draw=teal,fill=teal,line width=.6pt,inner sep=0pt,minimum size=5.2pt},
  port/.style={circle,draw=ink,fill=white,line width=.95pt,inner sep=0pt,minimum size=5.5pt},
  heading/.style={anchor=west,font=\normalsize\bfseries,inner sep=0pt},
  vname/.style={font=\small,inner sep=1.4pt}
}
% Horizontal alignment of the three non-sinks and their replacement pieces.
\def\Upos{0}
\def\Vpos{5.48}
\def\Spos{8.54}
\def\Zpos{11.60}
% The nine leaf sinks. Each row lists the parent, the attachment vertex,
% the name of the sink, and its position relative to the parent.
\def\sinkname#1#2{#1_{#2}}
\def\Leaves{u/x1/p1/-1.13/1,u/y1/p2/-1.13/-1,u/y2/p3/1.13/-1,%
            v/x1/q1/-1.13/1,v/y1/q2/-1.13/-1,v/y2/q3/1.13/-1,%
            z/x2/r1/1.13/1,z/y1/r2/-1.13/-1,z/y2/r3/1.13/-1}
% (a) The arcs among the other four vertices are u -> v -> s <- z.
\node[heading] at (-2.10,7.93) {(a)\quad Oriented tree $T$};
\node[anchor=east,inner sep=0pt,font=\small] at (13.70,7.93)
  {Outdegree $4$ $\mapsto$ pair of pentagons\qquad Sink $\mapsto K_2$};
\begin{scope}[shift={(0,5.87)}]
  \foreach \p/\xx in {u/\Upos,v/\Vpos,z/\Zpos}
    \node[branch] (T\p) at (\xx,0) {$\p$};
  \node[full] (Ts) at (\Spos,0) {};
  \node[above=3.8pt] at (Ts.north) {$s$};
  \foreach \from/\to in {u/v,v/s,z/s}
    \draw[arcT] (T\from)--(T\to);
  \foreach \p/\a/\leaf/\dx/\dy in \Leaves {
    \node[full] (T\leaf) at ([xshift=\dx cm,yshift=\dy cm]T\p.center) {};
    \draw[arcT] (T\p)--(T\leaf);
    \node at ([yshift=\dy*.35cm]T\leaf.center) {$\expandafter\sinkname\leaf$};
  }
\end{scope}
% (b) Every unlabelled w_1 w_2 edge joins the two cycles of one pair.
\draw[ink!23,line width=.45pt] (-2.10,3.94)--(13.70,3.94);
\node[heading] at (-2.10,3.44) {(b)\quad Resulting graph $G\in\mathcal E$};
\node[anchor=east,inner sep=0pt,font=\small] (edgekey) at (13.70,3.44)
  {Edge representing an arc of $T$};
\draw[link] ([xshift=-.85cm]edgekey.west)--([xshift=-.18cm]edgekey.west);
\node[anchor=east,inner sep=0pt,font=\small] (portkey) at ([xshift=-1.40cm]edgekey.west)
  {Attachment vertex};
\node[port] at ([xshift=-.27cm]portkey.west) {};
\foreach \p/\xx in {u/\Upos,v/\Vpos,z/\Zpos}{
  \begin{scope}[shift={(\xx,0)}]
    \foreach \i/\k in {1/-1,2/1}{
      \coordinate (\p-w\i) at (\k*.45,0);
      \coordinate (\p-x\i) at (\k*1.13,.83);
      \coordinate (\p-y\i) at (\k*1.13,-.83);
      \coordinate (\p-a\i) at (\k*2.10,.51);
      \coordinate (\p-b\i) at (\k*2.10,-.51);
      \draw[block,fill=teal!4] (\p-w\i)--(\p-x\i)--(\p-a\i)
                            --(\p-b\i)--(\p-y\i)--cycle;
    }
    \draw[block] (\p-w1)--(\p-w2);
    \node[above=3pt,font=\normalsize] at (0,0) {$P_{\p}$};
  \end{scope}
}
% The leaf sinks become vertical copies of K_2.
\foreach \p/\a/\leaf/\dx/\dy in \Leaves {
  \coordinate (\leaf-in) at ([yshift=\dy*.78cm]\p-\a);
  \coordinate (\leaf-end) at ([yshift=\dy*.76cm]\leaf-in);
  \draw[link] (\p-\a)--(\leaf-in);
  \draw[block] (\leaf-in)--(\leaf-end);
  \foreach \endpt in {in,end} \node[full] at (\leaf-\endpt) {};
  \node at ([yshift=\dy*.35cm]\leaf-end) {$\expandafter\sinkname\leaf$};
}
% u -> v uses x_2 of P_u and a_1 of P_v.
\draw[link] (u-x2) to[out=25,in=145] (v-a1);
% v -> s and z -> s use the same endpoint of the K_2 replacing s.
\coordinate (s-in) at (\Spos,1.33);
\coordinate (s-end) at (\Spos,.57);
\draw[link] (v-x2)--(s-in)--(z-x1);
\draw[block] (s-in)--(s-end);
\node[full] at (s-in) {};
\node[full] at (s-end) {};
\node[above=6pt] at (s-in) {$s$};
% Draw the vertices last so that the white attachment vertices stay open.
\foreach \p in {u,v,z}{
  \foreach \a in {w1,w2,a1,a2,b1,b2}
    \node[full] at (\p-\a) {};
  \foreach \a in {x1,x2,y1,y2}
    \node[port] at (\p-\a) {};
}
\node[vname,left=3pt,yshift=6.7pt] at (u-x1) {$x_1$};
\node[vname,left=3pt,yshift=-6.7pt] at (u-y1) {$y_1$};
\node[vname,right=3pt,yshift=-6.7pt] at (u-y2) {$y_2$};
\node[vname,above=4.5pt] at (u-x2) {$x_2$};
\node[vname,left=3.4pt,yshift=-3.5pt]  at (v-a1) {$a_1$};
\node[vname,above=4.5pt] at (v-x2) {$x_2$};
\node[vname,above=4.5pt] at (z-x1) {$x_1$};
\end{tikzpicture}%
}
\caption{A graph in $\mathcal E$ constructed from three pairs of pentagons and ten copies of $K_2$.}
\label{fig:family-E}
\end{figure}
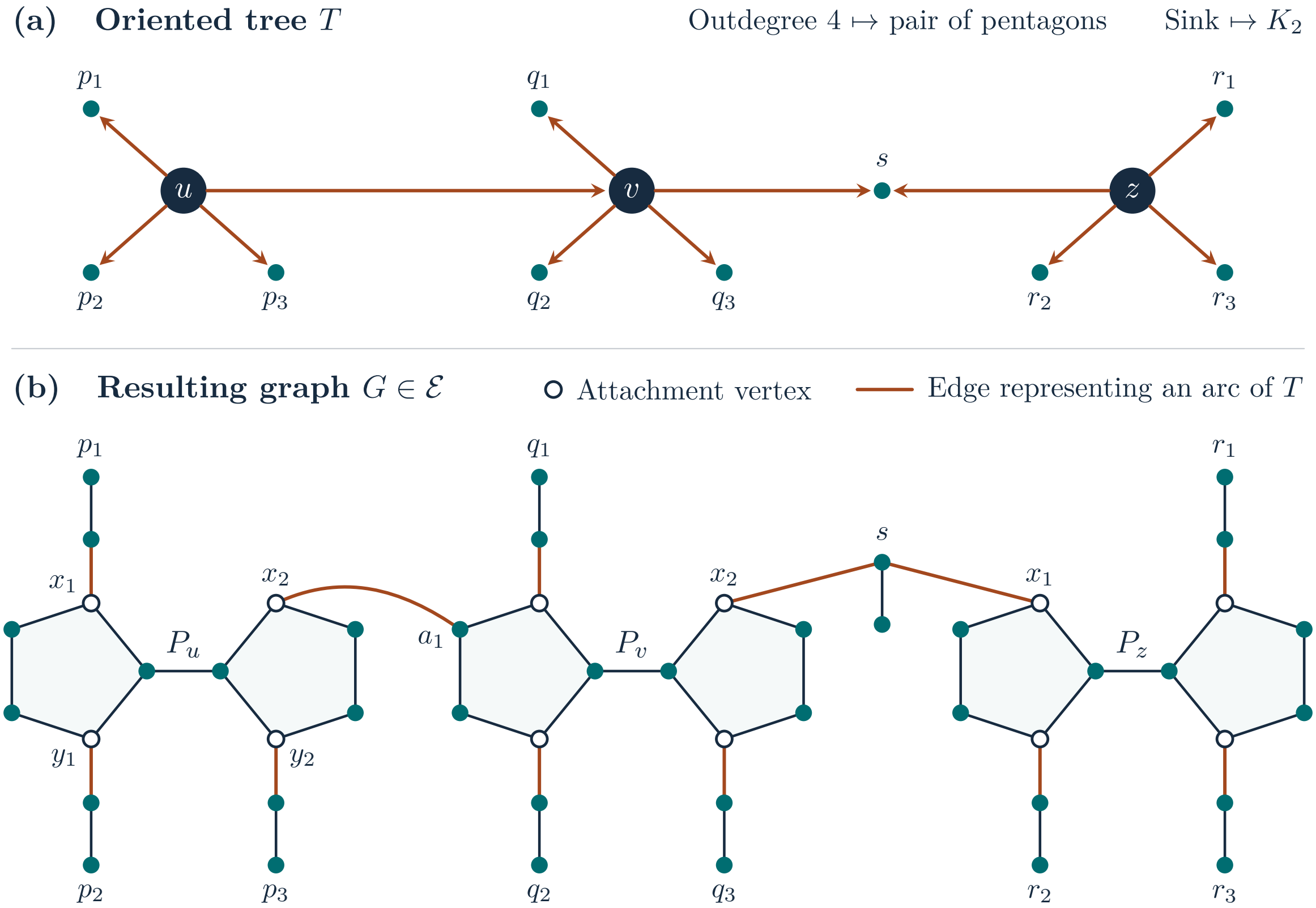
\endgroup

\begin{theorem}\label{thm:classification}
A connected triangle-free subcubic graph $G$ attains equality in~\eqref{eq:sharp} if and only if $G\in\mathcal E$. If $G$ is constructed from $t$ pairs of pentagons, then
\[
 |V(G)|=16t+2,\qquad \diss(G)=12t+2,\qquad \alpha(G)=7t+1.
\]
The unique maximum dissociation set of $G$ consists of all vertices other than the attachment vertices.
\end{theorem}

Section~\ref{sec:examples} presents our counterexamples and establishes the sharpness of~\eqref{eq:sharp}.
Sections~\ref{sec:proof-main} and~\ref{sec:equality} contain the proofs of Theorems~\ref{thm:main} and~\ref{thm:classification}, respectively.
In Section~\ref{sec:further}, we give a linear-time algorithm for recognizing graphs in $\mathcal E$ and characterize equality in two bounds for triangle-free cubic graphs.
Section~\ref{sec:remarks} concludes with open questions.

\section{Counterexamples and sharpness}\label{sec:examples}
We characterize equality in~\eqref{eq:conj} for connected subcubic bipartite graphs, identify the unique smallest counterexample to~\eqref{eq:conj}, and use $G_t$ to show that both constants in~\eqref{eq:sharp} are best possible.

\subsection{A counting lemma and the bipartite case}\label{sec:prelim}

For a connected graph $G$, let $\beta(G)=|E(G)|-|V(G)|+1$ denote its cycle rank.

\begin{lemma}\label{lem:count}
Let $G$ be a connected subcubic graph of order $n$, let $D$ be a dissociation set, and put $\overline D=V(G)\setminus D$. Then
\begin{equation}\label{eq:count}
 5|D|\le 4n+2-2\beta(G).
\end{equation}
Equality holds if and only if the following three conditions are satisfied.
\begin{enumerate}
\renewcommand{\theenumi}{(\roman{enumi})}
\renewcommand{\labelenumi}{\textup{\theenumi}}
\setlength{\itemsep}{0pt}
\setlength{\parskip}{0pt}
\item\label{cond:matching} $G[D]$ is a disjoint union of edges.
\item\label{cond:independent} $\overline D$ is independent.
\item\label{cond:degree} Each vertex of $\overline D$ has degree three in $G$.
\end{enumerate}
\end{lemma}
\begin{proof}
We have
\begin{equation}\label{eq:edges}
 n-1+\beta(G)=|E(G)|
 = |E(G[D])|+\sum_{v\in\overline D}d_G(v)-|E(G[\overline D])|
 \le \tfrac12|D|+3(n-|D|).
\end{equation}
Rearranging gives~\eqref{eq:count}. All three estimates are tight if and only if conditions~\textup{\ref{cond:matching}--\ref{cond:degree}} hold.
\end{proof}

For a connected subcubic bipartite graph $G$ of order $n$, combining $\alpha(G)\ge n/2$ with Lemma~\ref{lem:count} strengthens the bound~\eqref{eq:conj} of Bock et al.~\cite{bock2023} to
\[
 \alpha(G)\ge\frac58\diss(G)-\frac14+\frac{\beta(G)}4.
\]
Since $\beta(G)>0$ if $G$ contains a cycle, we ask which subcubic trees attain equality in~\eqref{eq:conj}.
\begin{proposition}\label{prop:extremal}
A connected subcubic bipartite graph $G$ of order $n$ attains equality in~\eqref{eq:conj} if and only if $G$ is a tree with a perfect matching and has a dissociation set $D$ satisfying conditions~\textup{\ref{cond:matching}--\ref{cond:degree}} of Lemma~\ref{lem:count}. In this case $D$ is the unique maximum dissociation set of $G$.
\end{proposition}
\begin{proof}
\emph{Sufficiency.}
Suppose that $G$ is a tree with a perfect matching and that $D$ satisfies conditions~\textup{\ref{cond:matching}--\ref{cond:degree}} of Lemma~\ref{lem:count}. The matching gives $\alpha(G)\le n/2$, so $\alpha(G)=n/2$ by bipartiteness. Since $\beta(G)=0$, Lemma~\ref{lem:count} gives $5|D|=4n+2$. Thus $D$ is maximum and equality holds in~\eqref{eq:conj}.

\emph{Necessity.}
Suppose that equality holds in~\eqref{eq:conj}. Then $\beta(G)=0$ and $\alpha(G)=n/2$, so $G$ is a tree. By the K\H{o}nig--Egerv\'ary theorem~\cite{bondy2008}, the matching number of $G$ is $n-\alpha(G)=n/2$, so $G$ has a perfect matching. Every maximum dissociation set attains equality in~\eqref{eq:count} and hence satisfies conditions~\textup{\ref{cond:matching}--\ref{cond:degree}}.

\emph{Uniqueness.}
Root $G$ arbitrarily and suppose that $D_1$ and $D_2$ are distinct maximum dissociation sets.
Choose $v\in D_1\triangle D_2$ farthest from the root.
By~\textup{\ref{cond:degree}}, every leaf lies in both sets, so $v$ has a child $u$.
By the choice of $v$, the sets agree on all descendants of $v$, including $u$ and its children.
If $u$ lies in neither set, then by~\textup{\ref{cond:independent}} all its neighbors, including $v$, lie in both.
If $u$ lies in both sets, then by~\textup{\ref{cond:matching}} each contains exactly one neighbor of $u$.
In this case, if a child of $u$ lies in both sets, then $v$ lies in neither.
Otherwise, no child of $u$ lies in either set, so both sets must contain $v$, the parent of $u$.
In all cases the sets agree on $v$, contradicting $v\in D_1\triangle D_2$.
\end{proof}

\subsection{The smallest counterexample}

\begin{figure}[H]
\centering
\begin{tikzpicture}[x=1cm,y=1cm]
\foreach \s/\kind in {0/0,8/1}{
\begin{scope}[xshift=\s cm]
\coordinate (1) at (-1.04,.36);\coordinate (2) at (0,1.12);\coordinate (3) at (1.04,.36);
\coordinate (4) at (.65,-.86);\coordinate (5) at (-.65,-.86);
\foreach \i/\x in {1/-1,3/1}{
\coordinate (a\i) at ({1.96*\x},.36);\coordinate (b\i) at ({2.88*\x},.36);
\draw[base] (\i)--(a\i)--(b\i);
\node[above=2.3pt] at (a\i) {$a_{\i}$};\node[above=2.3pt] at (b\i) {$b_{\i}$};}
\draw[base] (1)--(2)--(3)--(4)--(5)--cycle;
\foreach \i/\pos in {1/below left,2/above,3/below right,4/below,5/below}
  \node[\pos=1.5pt] at (\i) {$u_{\i}$};
\foreach \v in {1,2,3,4,5,a1,a3,b1,b3}{\vtx{\v}}
\ifnum\kind=0
 \foreach \v in {1,3,b1,b3}{\sel{\v}}
 \node[font=\small] at (0,-1.88) {Maximum independent set, $|I|=4$};
\else
 \draw[chosen] (a1)--(b1) (a3)--(b3) (4)--(5);
 \foreach \v in {2,4,5,a1,a3,b1,b3}{\sel{\v}}
 \node[font=\small] at (0,-1.88) {Maximum dissociation set, $|D|=7$};
\fi
\end{scope}}
\end{tikzpicture}
\caption{The unique counterexample of order nine, up to isomorphism. Filled vertices give a maximum independent set on the left and a maximum dissociation set on the right.}
\label{fig:nine}
\end{figure}
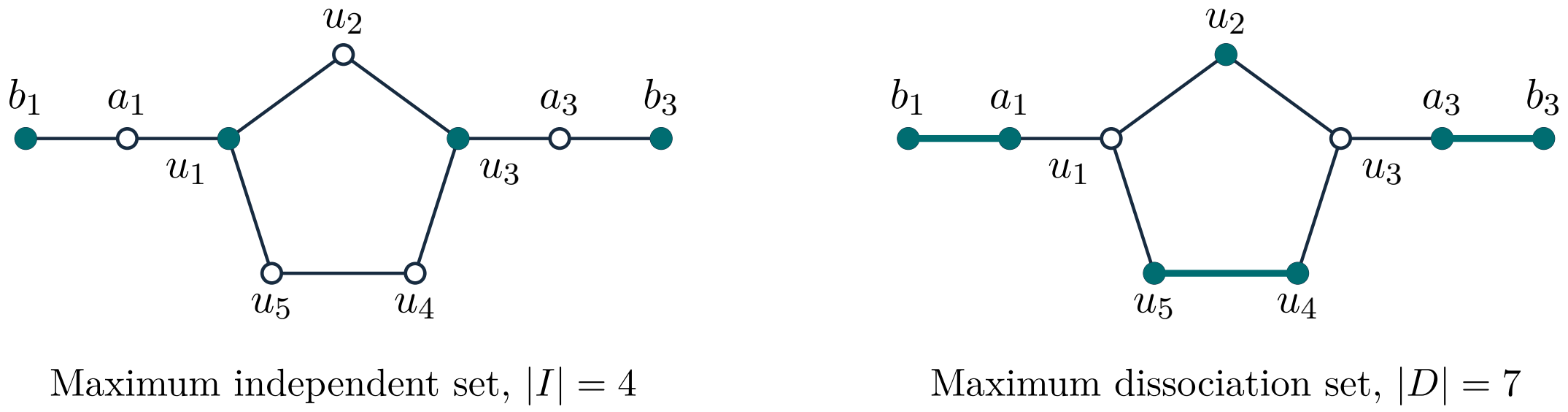

Let $F$ be the graph obtained from the $5$-cycle $u_1u_2u_3u_4u_5u_1$ by attaching the pendant paths $u_1a_1b_1$ and $u_3a_3b_3$ at the nonadjacent vertices $u_1$ and $u_3$, respectively.
The resulting graph $F$ (Figure~\ref{fig:nine}) is connected, triangle-free and subcubic.

\begin{proposition}\label{prop:nine}
The graph $F$ violates~\eqref{eq:conj}. Every connected triangle-free subcubic graph of order at most nine that violates~\eqref{eq:conj} is isomorphic to $F$.
\end{proposition}
\begin{proof}
An independent set of $F$ contains at most two vertices of the cycle and at most one endpoint of each of $a_1b_1$ and $a_3b_3$. The set $\{u_1,u_3,b_1,b_3\}$ attains this bound. Any four vertices of the cycle contain a path on three vertices, so $\diss(F)\le 3+4=7$. Since $F-\{u_1,u_3\}\cong 3K_2\cup K_1$, we obtain
\[
 \alpha(F)=4<\frac{33}{8}=\frac58\diss(F)-\frac14.
\]

Now let $G$ be a counterexample of order $n\le9$ and let $D$ be a maximum dissociation set of size $d$. By Lemma~\ref{lem:count}, $5d\le4n+2$, so $d\le7$ and $d=7$ requires $n=9$.
For $d\in\{1,2,3,5\}$ the bound $\alpha(G)\ge\lceil d/2\rceil$ implies~\eqref{eq:conj}.
Suppose that $d\in\{4,6\}$. If $G[D]$ has an isolated vertex, it has at least two, and taking one vertex from each component gives $\alpha(G)\ge d/2+1$. Otherwise, $G[D]$ is a matching. Since $G$ is connected, there is a vertex $x\notin D$. As $G$ is triangle-free, on each matching edge we can choose an endpoint nonadjacent to $x$. Together with $x$ these endpoints again give $\alpha(G)\ge d/2+1$. Both cases imply~\eqref{eq:conj}.

Hence $n=9$ and $d=7$. Then $\alpha(G)\le4$, so $G[D]\cong 3K_2\cup K_1$. Let $w$ be its isolated vertex and let $\overline D=\{x,y\}$. If $xw\notin E(G)$, we can take $x,w$ and one endpoint nonadjacent to $x$ from each of the three edges, a contradiction. Hence $xw,yw\in E(G)$, so $xy\notin E(G)$.
If each of the three edges has an endpoint adjacent to neither $x$ nor $y$, those endpoints together with $x,y$ form an independent set of size five. Thus both endpoints of some edge $ab$ have a neighbor in $\{x,y\}$. By triangle-freeness we may assume that $xa,yb\in E(G)$. This gives the $5$-cycle $xwybax$.
Each remaining edge of $G[D]$ must have a connection to $\{x,y\}$, and each of $x,y$ has room for only one more neighbor. Consequently $G\cong F$.
\end{proof}

\needspace{18\baselineskip}
\subsection{An infinite extremal family}

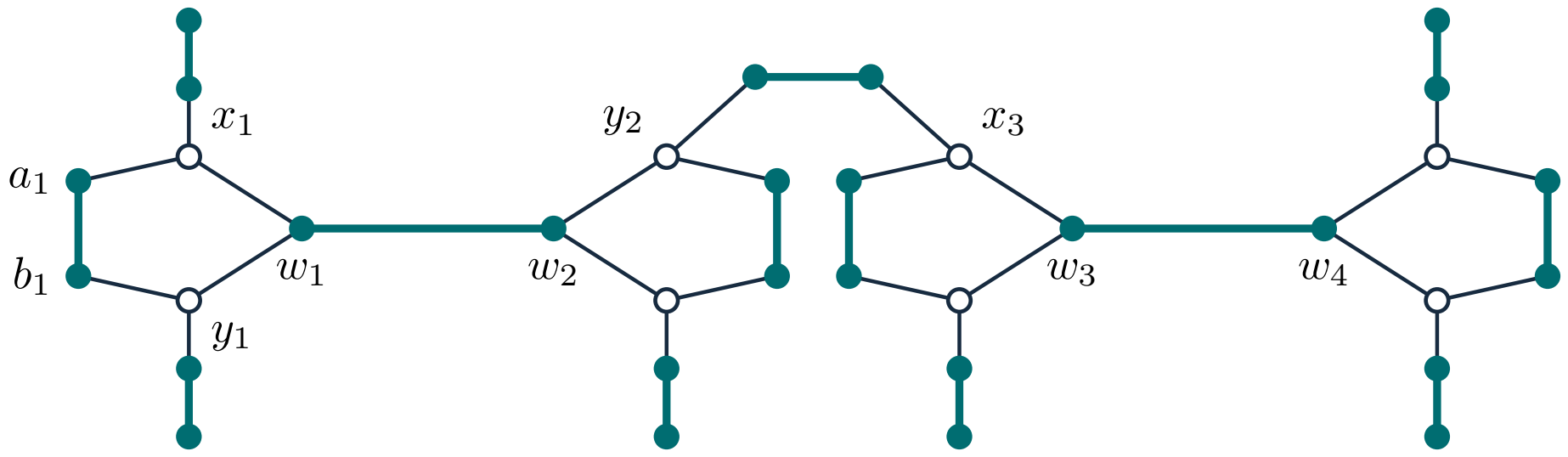
\begin{figure}[H]
\centering
\begin{tikzpicture}[x=1cm,y=1cm]
\foreach \i/\x/\sg in {1/0/1,2/1.96/-1,3/6/1,4/7.96/-1}{
 \coordinate (w\i) at (\x,0);
 \coordinate (x\i) at ({\x-.68},.86);\coordinate (y\i) at ({\x+.68},.86);
 \ifnum\sg=1
  \coordinate (x\i) at ({\x-.88},.56);\coordinate (y\i) at ({\x-.88},-.56);
  \coordinate (a\i) at ({\x-1.74},.37);\coordinate (b\i) at ({\x-1.74},-.37);
 \else
  \coordinate (x\i) at ({\x+.88},-.56);\coordinate (y\i) at ({\x+.88},.56);
  \coordinate (a\i) at ({\x+1.74},-.37);\coordinate (b\i) at ({\x+1.74},.37);
 \fi
 \draw[base] (w\i)--(x\i)--(a\i)--(b\i)--(y\i)--cycle;
 \draw[chosen] (a\i)--(b\i);
 \node[below=3pt] at (w\i){\small $w_{\i}$};
}
\draw[chosen] (w1)--(w2) (w3)--(w4);
\foreach \v/\dy in {x1/1,y1/-1,x2/-1,y3/-1,x4/-1,y4/1}{
 \path (\v) ++(0,{.53*\dy}) coordinate (p) ++(0,{.53*\dy}) coordinate (q);
 \draw[base] (\v)--(p);\draw[chosen] (p)--(q);\sel{p}\sel{q}}
\coordinate (r) at (3.53,1.18);\coordinate (s) at (4.43,1.18);
\draw[base] (y2)--(r) (s)--(x3);\draw[chosen] (r)--(s);\sel{r}\sel{s}
\node[above left=1pt] at (y2){\small$y_2$};\node[above right=1pt] at (x3){\small$x_3$};
\node[above right=1pt] at (x1){\small $x_1$};
\node[below right=1pt] at (y1){\small $y_1$};
\node[left=2pt] at (a1){\small $a_1$};
\node[left=2pt] at (b1){\small $b_1$};
\foreach \i in {1,2,3,4}{\sel{w\i}\sel{a\i}\sel{b\i}\vtx{x\i}\vtx{y\i}}
\end{tikzpicture}
\caption{The graph $G_2$. The filled vertices induce a matching of size $13$.}
\label{fig:chain}
\end{figure}

For each integer $t\ge1$, we construct $G_t$ from $2t$ pairwise disjoint pentagons $C_i=x_iw_iy_ib_ia_ix_i$, $1\le i\le 2t$.
For $1\le j\le t$, add the edge $w_{2j-1}w_{2j}$ to form the $j$th pair of pentagons.
For $1\le j<t$, join $y_{2j}$ to $x_{2j+1}$ by a path of length three with two new internal vertices.
Finally, attach a pendant path of length two to each vertex in $\{x_i,y_i:1\le i\le 2t\}$ that is not an endpoint of a joining path.
Figure~\ref{fig:chain} illustrates $G_2$.

\begin{proposition}\label{prop:sharp}
For every integer $t\ge1$, the graph $G_t$ is connected, triangle-free and subcubic, and satisfies
\[
 |V(G_t)|=16t+2,\qquad \alpha(G_t)=7t+1,\qquad \diss(G_t)=12t+2.
\]
\end{proposition}
\begin{proof}
By construction, $G_t$ is connected and subcubic. Since every edge outside the pentagons is a bridge, $G_t$ is triangle-free.

There are $t-1$ joining paths and $4t-2(t-1)=2t+2$ pendant paths. Their new vertices form $3t+1$ disjoint adjacent pairs. Thus $|V(G_t)|=10t+2(3t+1)=16t+2$.
Each independent set contains at most two vertices of each cycle and at most one vertex of each new pair.
To attain this bound, take $x_i,b_i$ on each cycle, the internal vertex nearest $y_{2j}$ on each joining path, and the leaf of every pendant path. Hence $\alpha(G_t)=4t+3t+1=7t+1$.

Let $D_t=V(G_t)\setminus\{x_i,y_i:1\le i\le 2t\}$. Then $G_t[D_t]$ is a matching, and the vertices outside $D_t$ are independent and have degree three. Hence $D_t$ satisfies conditions~\textup{\ref{cond:matching}--\ref{cond:degree}} of Lemma~\ref{lem:count}, so $\diss(G_t)=|D_t|=6t+2(3t+1)=12t+2$.
\end{proof}

Proposition~\ref{prop:sharp} gives
\begin{equation}\label{eq:gap}
 12\alpha(G_t)=7\diss(G_t)-2,\qquad
 \frac58\diss(G_t)-\frac14-\alpha(G_t)=\frac t2.
\end{equation}
If $\alpha(G)\ge a\,\diss(G)-b$ holds for all graphs in Theorem~\ref{thm:main}, then~\eqref{eq:gap} gives $b\ge(a-\tfrac7{12})(12t+2)+\tfrac16$ for every $t\ge1$. Hence $a\le7/12$, and $b\ge1/6$ when $a=7/12$.

\section{Proof of Theorem~\ref{thm:main}}\label{sec:proof-main}

\subsection{Reduction to an independence lemma}\label{sec:reduction}

The proof of Theorem~\ref{thm:main} relies on the
following lower bound on the independence number of
a connected graph with a prescribed family of pairwise
edge-disjoint $4$-cycles.

\begin{lemma}\label{lem:aux}
Let $H$ be a connected graph, let $\QQ$ be a family of pairwise edge-disjoint $4$-cycles of $H$, and let $P$ be an independent set of $H$ disjoint from the vertex sets of all cycles in $\QQ$. Then
\begin{equation}\label{eq:aux}
 6\alpha(H)\ge 3|V(H)|-|E(H)|+|\QQ|+\frac{|P|}{2}-1.
\end{equation}
\end{lemma}
The cycles may have chords and may share vertices. No degree bound is imposed on $H$.
We prove Lemma~\ref{lem:aux} in Sections~\ref{sec:structure}--\ref{sec:complete}.

\begin{proof}[Proof of Theorem~\ref{thm:main} assuming Lemma~\ref{lem:aux}]
The lower bound is immediate for $K_1$ and $K_2$. Suppose that $|V(G)|\ge3$ and fix a maximum dissociation set $D$ of $G$.
Let $P$ be the set of isolated vertices of $G[D]$, let $M=E(G[D])$ and let $R=V(G)\setminus D$.
Put $p=|P|$, $q=|M|$ and $r=|R|$. Then $\diss(G)=p+2q$, and $R$ is nonempty because $G$ is connected.

Start with $H=G[R\cup P]$ and $\QQ=\varnothing$. Process the edges of $M$ in an arbitrary order. For $e=uv\in M$, let
\[
 A_e=N_G(u)\cap R,\qquad B_e=N_G(v)\cap R,\qquad k_e=|A_e|+|B_e|.
\]
Connectivity gives $k_e\ge1$. Since $G$ is triangle-free, $A_e\cap B_e=\varnothing$, and since $G$ is subcubic, both sets have size at most two.
If both sets are nonempty, add all missing edges between $A_e$ and $B_e$ to $H$. If one set is empty and $k_e=2$, join the two vertices of the other set if necessary. No edge is needed when $k_e=1$.
Thus $H[A_e\cup B_e]$ is connected after this step. The extra edge in the one-sided case serves only to ensure connectivity.

If $k_e=4$ and all four edges of the resulting $K_{2,2}$ were added at this step, include its $4$-cycle in $\QQ$.
Thus the cycles in $\QQ$ are edge-disjoint and contained in $H[R]$. At the step for $e$, the increase in $|E(H)|-|\QQ|$ is at most $k_e-1$. Indeed, for $k_e=4$, either at most three edges are new or we add four edges and record a cycle. For $k_e\le3$ the assertion follows directly from the construction.

The final graph $H$ is connected. Each subpath of a path in $G$ passing through a component $uv$ of $G[D]$ can be replaced by a walk in $H[A_e\cup B_e]$. Also, $P$ is still independent. Put $m_R=|E(G[R])|$ and let $m_{PR}$ count the edges between $P$ and $R$. Summing the degrees in $G$ of the vertices of $R$ gives
\[
 2m_R+m_{PR}+\sum_{e\in M} k_e\le3r.
\]
Consequently,
\begin{equation}\label{eq:cost}
 |E(H)|-|\QQ|\le m_R+m_{PR}+\sum_{e\in M}(k_e-1)
 \le 3r-q-m_R.
\end{equation}

Let $I$ be a maximum independent set of $H$. For each $e=uv\in M$, the set $I$ cannot meet both $A_e$ and $B_e$. We can therefore choose one endpoint of $e$ having no neighbor in $I$. Since the edges of $M$ induce a matching and neither endpoint of any such edge is adjacent to $P$, all the chosen endpoints can be added to $I$ simultaneously in $G$. Applying Lemma~\ref{lem:aux} and~\eqref{eq:cost}, we get
\begin{align*}
 6\alpha(G)&\ge 6q+6\alpha(H)\\
 &\ge 6q+3(r+p)-(3r-q-m_R)+p/2-1\\
 &=\tfrac72\diss(G)+m_R-1.
\end{align*}
This proves~\eqref{eq:sharp}, since $m_R\ge0$. The sharpness assertions follow from~\eqref{eq:gap}.
\end{proof}

We record the equality conditions for use in Section~\ref{sec:equality}. If $G\ne K_2$ attains equality in~\eqref{eq:sharp}, then for every maximum dissociation set $D$ we have $m_R=0$, and equality holds in Lemma~\ref{lem:aux} and in both inequalities of~\eqref{eq:cost}. Thus $R$ is independent, every vertex of $R$ has degree three in $G$, and each step for $e\in M$ increases $|E(H)|-|\QQ|$ by exactly $k_e-1$.

\subsection{Structure of a minimum counterexample}\label{sec:structure}
Suppose that Lemma~\ref{lem:aux} is false and choose a counterexample $(H,\QQ,P)$ minimizing $|V(H)|+|E(H)|$. Call the members of $\QQ$ the \emph{specified cycles}. Write $n=|V(H)|$, $m=|E(H)|$ and $f=|\QQ|$.

Deleting one edge from each specified cycle preserves connectivity, since the remaining three edges of each cycle provide a detour and the cycles are edge-disjoint. Thus $m-f\ge n-1$.
If $n\le4$ and $H$ is not complete, then $\alpha(H)\ge2$, whereas the right-hand side of~\eqref{eq:aux} is at most $5n/2\le10$.
Complete graphs also satisfy~\eqref{eq:aux}. This is immediate for $n\le3$. In $K_4$ we have $f\le1$, and $f=1$ implies $P=\varnothing$. In $K_5$ we have $f\le1$, since deleting the edges of two edge-disjoint $4$-cycles would leave a simple graph with two edges and all degrees even. In $K_6$ we have $f\le\lfloor 15/4\rfloor=3$, so the right-hand side is at most $11/2$. For $n\ge7$, use $f\le m/4$ and $|P|\le1$ to bound the right-hand side by $3n-3n(n-1)/8-1/2\le6$.
Hence $n\ge5$ and $H$ is not complete.

\medskip\noindent
\textbf{Claim 1.} \emph{For each edge $e$ of $H$, $\alpha(H-e)=\alpha(H)+1$. Moreover, $H$ has no cutvertex.}

\begin{proof}
Suppose $\alpha(H-e)=\alpha(H)$. If $H-e$ is connected, discard the specified cycle containing $e$, if one exists. The right-hand side of~\eqref{eq:aux} does not decrease, contradicting minimality. If $e$ is a bridge, it lies on no specified cycle.
Applying minimality to the two components of $H-e$
with the corresponding restrictions of $\QQ$ and $P$
and adding the resulting inequalities, we obtain
\[
\begin{aligned}
6\alpha(H)
&=6\alpha(H-e)\\
&\ge 3|V(H)|-(|E(H)|-1)+|\QQ|+\frac{|P|}{2}-2\\
&=3|V(H)|-|E(H)|+|\QQ|+\frac{|P|}{2}-1,
\end{aligned}
\]
again a contradiction.
Deleting an edge increases the independence number
by at most one, proving the first assertion.
In particular, every maximum independent set of $H-e$
contains both ends of $e$.

Suppose that $v$ is a cutvertex. Partition the components of $H-v$ into two nonempty groups with vertex unions $A$ and $B$. Choose neighbors $a\in A$ and $b\in B$ of $v$. Removing $v$ from a maximum independent set of $H-va$ gives an independent set of $H-v$ of size $\alpha(H)$, and hence a maximum one. Since no edge joins $A$ to $B$, its restriction to $B$ is maximum in $H[B]$ and avoids $N_H(v)$. Similarly, using $H-vb$ gives a maximum independent set of $H[A]$ avoiding $N_H(v)$. The union of these two sets and $\{v\}$ has size $\alpha(H-v)+1=\alpha(H)+1$, a contradiction.
\end{proof}

\noindent
\textbf{Claim 2.} \emph{There are no distinct nonadjacent vertices $u,v$ with $N_H(u)\subseteq N_H(v)$. No vertex has a neighborhood inducing a clique.}

\begin{proof}
Suppose $N_H(u)\subseteq N_H(v)$ for distinct nonadjacent $u,v$ and take $x\in N_H(u)$. A maximum independent set of $H-vx$ contains $v,x$ and misses $u$. Since every other neighbor of $u$ is adjacent to $v$, replacing $x$ by $u$ gives an independent set of $H$ of size $\alpha(H)+1$.

Next suppose that $N_H(u)$ induces a clique. As $H$ is connected and not complete, there exists an edge $xy$ with $x\in N_H(u)$ and $y\notin N_H[u]$. A maximum independent set of $H-xy$ contains $x,y$ and no vertex of $N_H[u]$ other than $x$. Replacing $x$ by $u$ gives the same contradiction.
\end{proof}

To express~\eqref{eq:aux} in terms of vertex weights, let $s(v)$ count the specified cycles containing $v$ and let $\epsilon(v)$ be $1$ if $v\in P$ and $0$ otherwise. For $v\in V(H)$, put
\[
 w(v)=12-2d_H(v)+s(v)+2\epsilon(v).
\]
For $S\subseteq V(H)$ put $w(S)=\sum_{v\in S}w(v)$. Since $\sum_v s(v)=4f$,
\begin{equation}\label{eq:total}
 w(V(H))=12n-4m+4f+2|P|.
\end{equation}
Thus~\eqref{eq:aux} is equivalent to $24\alpha(H)\ge w(V(H))-4$.

\needspace{10\baselineskip}
\medskip\noindent
\textbf{Claim 3.} \emph{The vertices of $H$ fall into the following three sets.}
\begin{center}
\begin{tabular}{ccccc}
\toprule
Set & $s(v)$ & $d_H(v)$ & Membership in $P$ & $w(v)$\\
\midrule
$X$&2&4&$v\notin P$&6\\
$Y$&1&3&$v\notin P$&7\\
$Z$&0&2&unrestricted&$8+2\epsilon(v)$\\
$Z$&0&3&$v\in P$&8\\
\bottomrule
\end{tabular}
\end{center}
\begin{proof}
By Claim~1, $\delta(H)\ge2$ and $H-v$ is connected for each $v$. Delete $v$ and discard all specified cycles through $v$. The change in the right-hand side of~\eqref{eq:aux} is
$d_H(v)-s(v)-3-\epsilon(v)/2$. Since $\alpha(H-v)\le\alpha(H)$, a nonnegative change would give a smaller counterexample. Hence
\begin{equation}\label{eq:deg}
 d_H(v)-s(v)<3+\epsilon(v)/2.
\end{equation}
If $s(v)=0$, this gives the two rows for $Z$. Otherwise, $s(v)\geq 1$, so $v\notin P$ and $\epsilon(v)=0$.
Since each specified cycle through $v$ contains two edges
incident with $v$ and the specified cycles are pairwise
edge-disjoint, we have $2s(v)\leq d_H(v)$.
Together with~\eqref{eq:deg}, this gives
\[
2s(v)\leq d_H(v)\leq s(v)+2.
\]
In particular, $s(v)\leq 2$.
Suppose that $d_H(v)=2$, and let $vxuyv$ be a specified
$4$-cycle through $v$. Since $x$ and $y$ are the only
neighbors of $v$, we have $uv\notin E(H)$. Moreover, both
$x$ and $y$ are adjacent to $u$ on this cycle, and hence
\[
N_H(v)=\{x,y\}\subseteq N_H(u),
\]
contrary to Claim~2. Thus $d_H(v)\geq 3$, and the only
possibilities for $(s(v),d_H(v))$ are $(2,4)$ and $(1,3)$,
corresponding to the rows for $X$ and $Y$, respectively.
\end{proof}

In the next three subsections, we use $n\ge5$ and
Claims~1--3 to construct a random independent set $I$
of $H$ satisfying
\[
24\E|I|\ge w(V(H)),
\]
where $\E$ denotes expectation. We first describe the
random selection procedure, then construct $I$, and
finally estimate $\E|I|$ by summing the contributions
of the different parts of $H$. This stronger estimate
will also be used in Section~\ref{sec:auxequal}.

\subsection{Choosing sides of the specified cycles}\label{sec:sides}

Our first step is to determine which vertices of $X\cup Y$
are eligible for inclusion in $I$.

Recall from Claim~3 that each vertex of $X$ lies on exactly
two specified cycles and each vertex of $Y$ lies on exactly
one. We call each of the two pairs of opposite vertices of
a specified cycle a \emph{side} of the cycle. Given a choice
of one side of each specified cycle, we call a vertex
$v\in X\cup Y$ \emph{available} if it lies on the chosen
side of every specified cycle containing it.

Although no edge of a specified cycle can have both ends
available, edges outside the specified cycles may still
prevent us from including all available vertices in $I$.
We therefore consider the family $\LL$ of the following paths. 

\begin{itemize}
\item An edge $uv$ outside the specified cycles with $u,v\in Y$.
\item A path $uzv$ with $u,v\in Y$, $z\in P\subseteq Z$ and $d_H(z)=2$.
\end{itemize}
These paths are vertex-disjoint, since each endpoint has only
one incident edge outside the specified cycles and each middle
vertex has degree two.
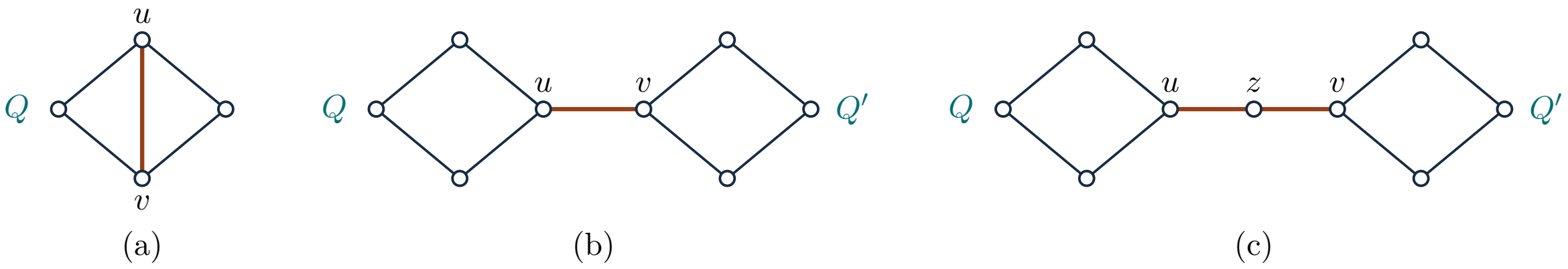
\begin{figure}[H]
\centering
\resizebox{0.98\linewidth}{!}{%
\begin{tikzpicture}[x=1cm,y=1cm]

% (a) A chord of a specified cycle
\begin{scope}
\coordinate (u) at (0,.83);
\coordinate (v) at (0,-.83);
\coordinate (a) at (-1,0);
\coordinate (b) at (1,0);
\draw[base] (u)--(a)--(v)--(b)--cycle;
\draw[special] (u)--(v);
\foreach \i in {u,v,a,b}{\vtx{\i}}
\node[above=2pt] at (u) {$u$};
\node[below=2pt] at (v) {$v$};
\node[teal] at (-1.50,0) {$Q$};
\node at (0,-1.65) {(a)};
\end{scope}

% (b) A one-edge path joining two distinct specified cycles
\begin{scope}[xshift=5.4cm]
\coordinate (u) at (-.60,0);
\coordinate (a) at (-1.60,.83);
\coordinate (b) at (-2.60,0);
\coordinate (c) at (-1.60,-.83);
\coordinate (v) at (.60,0);
\coordinate (d) at (1.60,.83);
\coordinate (e) at (2.60,0);
\coordinate (f) at (1.60,-.83);
\draw[base] (u)--(a)--(b)--(c)--cycle;
\draw[base] (v)--(d)--(e)--(f)--cycle;
\draw[special] (u)--(v);
\foreach \i in {u,v,a,b,c,d,e,f}{\vtx{\i}}
\node[above=2pt] at (u) {$u$};
\node[above=2pt] at (v) {$v$};
\node[teal] at (-3.10,0) {$Q$};
\node[teal] at (3.10,0) {$Q'$};
\node at (0,-1.65) {(b)};
\end{scope}

% (c) A two-edge path joining two distinct specified cycles
\begin{scope}[xshift=13.3cm]
\coordinate (u) at (-1,0);
\coordinate (a) at (-2,.83);
\coordinate (b) at (-3,0);
\coordinate (c) at (-2,-.83);
\coordinate (v) at (1,0);
\coordinate (d) at (2,.83);
\coordinate (e) at (3,0);
\coordinate (f) at (2,-.83);
\coordinate (z) at (0,0);
\draw[base] (u)--(a)--(b)--(c)--cycle;
\draw[base] (v)--(d)--(e)--(f)--cycle;
\draw[special] (u)--(z)--(v);
\foreach \i in {u,v,a,b,c,d,e,f,z}{\vtx{\i}}
\node[above=2pt] at (u) {$u$};
\node[above=2pt] at (v) {$v$};
\node[above=2pt] at (z) {$z$};
\node[teal] at (-3.50,0) {$Q$};
\node[teal] at (3.50,0) {$Q'$};
\node at (0,-1.65) {(c)};
\end{scope}

\end{tikzpicture}%
}
\caption{The red edges illustrate all three possible configurations of paths in $\LL$.}
\label{fig:paths}
\end{figure}

If both ends of a path of the first kind lie on the same
specified cycle, the edge is a chord of that cycle. The ends
of a path $uzv$ of the second kind cannot lie on the same
specified cycle. Indeed, if $uv\in E(H)$, then $N_H(z)$
induces a clique. Otherwise $u,v$ are opposite vertices,
and for either remaining vertex $a$ of the cycle we have
$za\notin E(H)$ and $N_H(z)\subseteq N_H(a)$.
Both conclusions contradict Claim~2.

Let $\BB$ consist of those specified cycles having a chord
in $\LL$. Let $Q=uavbu\in\BB$, where $uv\in\LL$ is a chord
of $Q$. Since $u,v\in Y$, the chord $uv$ is the only edge
incident with either of them outside $Q$. In particular,
$N_H(u)=\{a,b,v\}$. If $ab\in E(H)$, then $N_H(u)$ induces
a clique, contrary to Claim~2. Thus $ab\notin E(H)$, and
$uv$ is the unique chord of $Q$.

If $a$ and $b$ both belonged to another specified cycle $Q'$,
then, since $ab\notin E(H)$, they would be opposite vertices
of $Q'$ as well. Let $x$ and $y$ be the other two vertices
of $Q'$. Since $a$ and $b$ lie on two specified cycles,
Claim~3 gives $a,b\in X$ and hence $d_H(a)=d_H(b)=4$.
It follows that
\[
N_H(a)=\{u,v,x,y\}=N_H(b),
\]
contrary to Claim~2. Since neither $u$ nor $v$ lies on
any other specified cycle, it follows that every $Q\in\BB$
shares at most one vertex with any other specified cycle.

If the chosen side of a specified cycle consists of the
endpoints of a chord in $\LL$, then at most one of these
vertices can be included in $I$. To offset this loss, we
coordinate the choices on certain pairs of cycles to increase
the probability that their common vertex is available.
At the same time, we require the availability events for
the two endpoints of each path in $\LL$ joining distinct
specified cycles to be independent.

Define a graph $J$ on $\QQ$ by joining distinct cycles
$Q,Q'$ if and only if both of the following conditions hold.
\begin{enumerate}
\item At least one of $Q,Q'$ belongs to $\BB$, and the two
cycles share a vertex $a\in X$.
\item No path in $\LL$ has one end on $Q$ and the other on $Q'$.
\end{enumerate}

To determine which pairs of specified cycles are to be
treated jointly, fix a maximal matching $M_J$ of $J$.
We now choose one side of each specified cycle at random
as follows.

\begin{figure}[H]
\centering
\begin{tikzpicture}[x=1cm,y=1cm]
\coordinate (a) at (0,0);\coordinate (u) at (-1,.83);\coordinate (v) at (-1,-.83);
\coordinate (b) at (-2,0);\coordinate (c) at (1,.83);\coordinate (d) at (1,-.83);\coordinate (e) at (2,0);
\draw[base] (a)--(u)--(b)--(v)--cycle (a)--(c)--(e)--(d)--cycle;
\draw[special] (u)--(v);
\foreach \i/\p in {a/below,u/above,v/below,b/left,c/above,d/below,e/right}{\vtx{\i}\node[\p=2pt] at (\i) {$\i$};}
\sel{a}\sel{b}\sel{e}
\node[teal] at (-2.95,0) {$Q$};\node[teal] at (2.95,0) {$Q'$};
\begin{scope}[xshift=7.8cm]
\coordinate (i) at (0,0);\coordinate (j) at (-1,.83);\coordinate (k) at (-1,-.83);
\coordinate (l) at (-2,0);\coordinate (m) at (1,.83);\coordinate (n) at (1,-.83);\coordinate (o) at (2,0);
\draw[base] (i)--(j)--(l)--(k)--cycle (i)--(m)--(o)--(n)--cycle;
\draw[special] (j)--(k);
\foreach \i/\p/\mylabel in {i/below/a,j/above/u,k/below/v,l/left/b,m/above/c,n/below/d,o/right/e}{\vtx{\i}\node[\p=2pt] at (\i) {$\mylabel$};}
\sel{j}\sel{k}\sel{m}\sel{n}
\node[teal] at (-2.95,0) {$Q$};\node[teal] at (2.95,0) {$Q'$};
\end{scope}
\end{tikzpicture}
\caption{The two equally likely choices for a matched pair of cycles meeting at $a$. Filled vertices indicate the chosen sides. At most one endpoint of the chord $uv$ will enter the independent set.}
\label{fig:joint}
\end{figure}
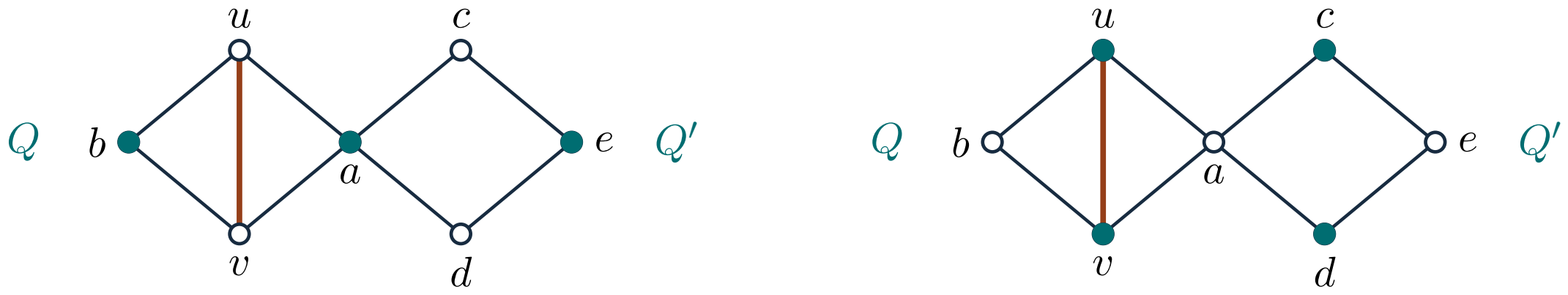

For each $QQ'\in M_J$, let $a$ be the unique common vertex
of $Q$ and $Q'$. With probability $1/2$, choose the two sides
containing $a$, and otherwise choose the two sides avoiding
$a$ (Figure~\ref{fig:joint}). For each unmatched cycle,
choose either side with probability $1/2$. Make the choices
for distinct matched pairs and unmatched cycles mutually
independent.

Each side of every specified cycle is chosen with probability
$1/2$. Since each vertex of $Y$ lies on exactly one specified
cycle, it is available with probability $1/2$.

Now let $a\in X$, and let $Q$ and $Q'$ be the two specified
cycles containing $a$. The vertex $a$ is available if and
only if the chosen sides of both cycles contain $a$.
If $QQ'\in M_J$, then $a$ is their unique common vertex
and is available with probability $1/2$. Otherwise, the
choices on $Q$ and $Q'$ are independent, even if either
or both are matched to other cycles. Hence $a$ is available
with probability $(1/2)^2=1/4$.

Finally, let $u$ and $v$ be the endpoints of a path in
$\LL$ joining two distinct specified cycles. By the second
condition in the definition of $J$, these cycles cannot be
matched to each other. Thus the events that $u$ is available
and that $v$ is available are independent.

\subsection{Constructing the random independent set}

We now construct an independent set $I$ of $H$ using the
available vertices of $X\cup Y$ and vertices of $Z$.

Put all available vertices of $X$ into $I$. For each
one-edge path in $\LL$, take one available endpoint if
there is one. For each two-edge path in $\LL$, take all
available endpoints, or the middle vertex if neither
endpoint is available. Let $Z_0$ be obtained from $Z$
by removing the middle vertices of the two-edge paths
in $\LL$.

For each component $T$ of $H[Z_0]$, let $Y_T$ consist of the vertices outside $T$ with a neighbor in $T$. By Claim~3, every edge incident with a vertex of $X$
lies on a specified cycle, so every neighbor of a vertex
of $X$ belongs to $X\cup Y$. Moreover, each removed
middle vertex has both neighbors in $Y$.
Since $T$ is a component of $H[Z_0]$, it follows that
$Y_T\subseteq Y$. For each $y\in Y$, the unique edge at $y$ outside the specified cycles either lies on a path in $\LL$ or joins $y$ to a unique component $T$. Thus the sets $Y_T$ are disjoint and each $y\in Y_T$ has just one neighbor in $T$.
Let $S_T$ be the set of available vertices of $Y_T$ and put
\[
 T'=T-N_T(S_T),\qquad N_T(S_T)=\{v\in V(T):N_H(v)\cap S_T\ne\varnothing\}.
\]
Add $S_T$ and a maximum independent set of $T'$ to $I$. The resulting set $I$ is independent, since every edge outside the specified cycles is accounted for on a path in $\LL$ or in some $H[V(T)\cup Y_T]$.

For each component $T$, we have $|I\cap(V(T)\cup Y_T)|=|S_T|+\alpha(T')$.

\medskip\noindent
\textbf{Claim 4.} \emph{For each component $T$ of $H[Z_0]$,}
\begin{equation}\label{eq:component}
 24\E\bigl(|S_T|+\alpha(T')\bigr)\ge w(V(T)\cup Y_T)+|Y_T|.
\end{equation}
\begin{proof}
Write $k=|V(T)|$ and $h=|Y_T|$. Let $s$ be the number of vertices in $V(T)\cap P$ of degree two in $H$, and let $\ell$ be the number of vertices of $T$ of degree three in $H$. All $\ell$ of the latter vertices lie in $P$ by Claim~3. Since $w(V(T))=8k+2s$, $w(Y_T)=7h$ and $\E|S_T|=h/2$, it suffices to prove
\begin{equation}\label{eq:component2}
 \E\alpha(T')\ge\frac k3+\frac{s}{12}-\frac h6 .
\end{equation}
Each member of $S_T$ excludes only one vertex of $T$. Thus $|V(T')|\ge k-|S_T|$ and $\E|V(T')|\ge k-h/2$, even if the choices at vertices of $Y_T$ are dependent.

Suppose first that $s=0$. Every nonempty induced subgraph of $T'$ has a vertex of degree at most two. Otherwise all its vertices would have degree three in $H$ and hence belong to the independent set $P$, a contradiction. Removing such a vertex repeatedly and coloring in reverse order gives a proper $3$-coloring. Therefore $\E\alpha(T')\ge \E|V(T')|/3\ge(k-h/2)/3$.

Now suppose that $s\ge1$. Summing degrees in $H$ over $V(T)$ yields
$2|E(T)|=2k+\ell-h$. Fix a spanning tree of $T$. There are $\rho=1+(\ell-h)/2$ edges outside this tree. Choose one endpoint of each of them. Deleting the chosen vertices that remain in $T'$ leaves a forest on at least $|V(T')|-\rho$ vertices. Taking a larger color class of this forest and then taking expectations gives
\[
 \E\alpha(T')\ge\frac{k-h/2-\rho}{2}
 =\frac k2-\frac\ell4-\frac12.
\]
Also, $V(T)\cap P$ is an independent set of size $s+\ell$, of which at most $|S_T|$ vertices are deleted. Thus $\E\alpha(T')\ge s+\ell-h/2$.
Taking the weighted average of these two bounds with weights $4/5$ and $1/5$ eliminates $\ell$ and gives
\begin{align*}
 \E\alpha(T')&\ge \frac{2k+s-2}{5}-\frac h{10}\\
 &=\frac k3+\frac{s}{12}-\frac h6+\frac{4(k+h)+7s-24}{60}.
\end{align*}
This proves~\eqref{eq:component2} for $k+h\ge5$.

It remains to consider $k+h\le4$. Since $n\ge5$, there is a vertex outside $V(T)\cup Y_T$. Hence $h\ge2$ by connectivity and Claim~1, as a single vertex in $Y_T$ would be a cutvertex. Thus $k\le2$.
If $k=1$, then $s\ge1$ implies that the sole vertex of $T$ is a degree-two vertex of $P$ with both neighbors in $Y$. It would have been removed in forming $Z_0$.
If $k=2$, then $h=2$. As $\delta(H)\ge2$, each end of $T$ has exactly one neighbor in $Y_T$. Since $s\ge1$ and $P$ is independent, $s=1$. Each end survives in $T'$ with probability $1/2$, so $\E\alpha(T')\ge\Pr(|V(T')|\ge1)\ge1/2>5/12$, as required.
\end{proof}

\subsection{Completing the proof}\label{sec:complete}
For $A\subseteq V(H)$, define the \emph{contribution} of $A$ to be $24\E|I\cap A|-w(A)$. To prove that $24\E|I|\ge w(V(H))$, it suffices to show that the contributions of the parts listed in Table~\ref{tab:weights} sum to a nonnegative number. 

Let $\LL_0$ consist of the paths in $\LL$ whose ends lie on distinct specified cycles. Set $L=|\LL_0|$ and $h_0=\sum_T |Y_T|$, where $T$ ranges over the components of $H[Z_0]$. The parts in the table partition $V(H)$, since the paths in $\LL$ and the sets $Y_T$ account for each vertex of $Y$ exactly once.

\begin{table}[!htb]
\centering\small
\caption{Contributions of the parts of the random independent set. A vertex of $X$ is paired if its two specified cycles are matched to each other in $M_J$.}
\label{tab:weights}
\begin{tabular}{@{}lccc@{}}
\toprule
Part $A$ & $\E|I\cap A|$ & $w(A)$ & Contribution\\
\midrule
An unpaired vertex of $X$ & $1/4$ & $6$ & $0$\\
A paired vertex of $X$ & $1/2$ & $6$ & $6$\\
The ends of a chord in $\LL$ & $1/2$ & $14$ & $-2$\\
The ends of a one-edge path in $\LL_0$ & $3/4$ & $14$ & $4$\\
The vertices of a two-edge path in $\LL_0$ & $5/4$ & $24$ & $6$\\
$V(T)\cup Y_T$ &\multicolumn{2}{c}{Claim 4} & $\ge |Y_T|$\\
\bottomrule
\end{tabular}
\end{table}

The ends of a chord in $\LL$ are available together with probability $1/2$, in which case we take just one of them. For a path in $\LL_0$, the probability that neither end is available is $1/4$ by independence. The expected number of selected vertices is $1-1/4=3/4$ for a one-edge path and $2\cdot(1/2)+1/4=5/4$ for a two-edge path. Thus each path in $\LL_0$ contributes at least four.

\needspace{9\baselineskip}
By Claim~4, the sets $V(T)\cup Y_T$ contribute at least $h_0$ in total. Each cycle of $\BB$ accounts for exactly one chord in $\LL$, and each edge of $M_J$ accounts for exactly one paired vertex of $X$. Summing the contributions gives
\begin{equation}\label{eq:balance}
 24\E|I|-w(V(H))\ge 6|M_J|-2|\BB|+4L+h_0.
\end{equation}

The following estimate shows that the right-hand side of~\eqref{eq:balance} is nonnegative.

\medskip\noindent
\textbf{Claim 5.} \emph{We have $2|\BB|\le h_0+4L+6|M_J|$.}
\begin{proof}
Consider the $2|\BB|$ ordered pairs $(Q,a)$ where $Q\in\BB$ and $a$ is a vertex of $Q$ not incident with its chord in $\LL$. We divide them into three classes.

If $a\in Y$, then $Q$ is its unique specified cycle. Since $Q$ has no second chord in $\LL$, either $a$ belongs to some $Y_T$ or it is an endpoint of a path in $\LL_0$. This gives at most $h_0+2L$ pairs.

If $a\in X$, let $Q'$ be its other specified cycle. When $QQ'\notin E(J)$, condition~2 in the definition of $J$ must fail, so a path in $\LL_0$ joins $Q$ and $Q'$. Its ends in $Y$ determine the two cycles, which share only $a$ since $Q\in\BB$. The two possible orders give at most $2L$ such pairs in total.

The remaining pairs have $a\in X$ and $QQ'\in E(J)$. Conversely, for each $Q\in\BB$ and each neighbor $Q'$ of $Q$ in $J$, the unique common vertex of $Q$ and $Q'$ gives one such pair. Thus the third class has size $\sum_{Q\in\BB}d_J(Q)$. Each vertex of $X$ lies on just two specified cycles, so $\Delta(J)\le4$. A cycle in $\BB$ has degree at most two in $J$ because its chord endpoints lie in $Y$.

Give each edge of $J$ weight equal to the number of its ends in $\BB$, so the total weight is $\sum_{Q\in\BB}d_J(Q)$. Since $M_J$ is maximal, every edge outside $M_J$ shares an endpoint with some edge of $M_J$. Assign it to one such edge and each matching edge to itself.

If both ends of a matching edge lie in $\BB$, each has at most one other incident edge, giving an assigned weight of at most $2+2+2=6$. Otherwise the end in $\BB$ has at most one other incident edge of weight at most two, and the other end has at most three further edges, each of weight one. The assigned weight is then at most $1+2+3=6$. Thus each matching edge accounts for at most six pairs in the third class. Combining the three estimates gives
\[
 2|\BB|\le (h_0+2L)+2L+\sum_{Q\in\BB}d_J(Q)
 \le h_0+4L+6|M_J|. \qedhere
\]
\end{proof}

Combining Claim~5 with~\eqref{eq:balance} yields $24\alpha(H)\ge24\E|I|\ge w(V(H))$. By~\eqref{eq:total} this contradicts the choice of $H$, proving Lemma~\ref{lem:aux} and hence Theorem~\ref{thm:main}.\hfill$\square$

\section{Proof of Theorem~\ref{thm:classification}}\label{sec:equality}
As shown in Section~\ref{sec:reduction}, equality in~\eqref{eq:sharp} for $G\ne K_2$ forces equality in Lemma~\ref{lem:aux}.
We use the resulting structure of the auxiliary graph $H$ and a bound involving odd cycle transversals to recover the pairs of pentagons in $G$.

\subsection{Equality in the independence lemma}\label{sec:auxequal}
We retain the notation of Section~\ref{sec:structure}. If $n\le4$ or $H$ is complete, the estimates there show that equality in~\eqref{eq:aux} is possible only for $H=K_4$ with $f=1$. For $n\ge5$, the argument in Sections~\ref{sec:sides}--\ref{sec:complete} uses only the conclusions of Claims~1--3 to obtain
\[
 24\alpha(H)\ge24\E|I|\ge w(V(H)).
\]
By~\eqref{eq:total}, equality in~\eqref{eq:aux} requires $24\alpha(H)=w(V(H))-4$. Thus, for $n\ge5$, at least one of Claims~1--3 must fail in any equality case.

Suppose equality holds in~\eqref{eq:aux} and $\alpha(H-e)=\alpha(H)$ for some edge $e$. Delete $e$ and discard the specified cycle containing it, if any. As in Claim~1, the right-hand sides of~\eqref{eq:aux} for the components of $H-e$ sum to at least the original right-hand side. Since their independence numbers sum to $\alpha(H)$, Lemma~\ref{lem:aux} forces equality in every component.

\begin{corollary}\label{cor:empty}
If equality holds in Lemma~\ref{lem:aux}, then $P=\varnothing$.
\end{corollary}
\begin{proof}
Suppose otherwise and choose a triple $(H,\QQ,P)$ attaining equality with $P\ne\varnothing$ and $n+m$ minimum. Since a specified cycle in $K_4$ covers all four vertices, $n\ge5$ and $H$ is not complete. If $\alpha(H-e)=\alpha(H)$, some component of $H-e$ retains a vertex of $P$ and attains equality by the preceding observation, contrary to minimality. The rest of Claim~1 and the proof of Claim~2 apply unchanged.

Since $H-v$ is connected and $\alpha(H-v)\le\alpha(H)$, Lemma~\ref{lem:aux} implies that deleting $v$ and discarding the specified cycles through it cannot increase the right-hand side of~\eqref{eq:aux}. If it stays unchanged, then $d_H(v)-s(v)=3+\epsilon(v)/2$. Integrality forces $\epsilon(v)=0$, so $H-v$ attains equality with the same nonempty set $P$, again contradicting minimality. Thus~\eqref{eq:deg} holds and Claim~3 follows as before. This contradicts the observation at the start of this subsection.
\end{proof}

\begin{lemma}\label{lem:partition}
If equality holds in Lemma~\ref{lem:aux}, then $V(H)$ can be partitioned into $\alpha(H)$ sets of four vertices, each inducing a $K_4$ and containing a specified cycle.
\end{lemma}
\begin{proof}
Suppose otherwise and choose a counterexample minimizing $n+m$. The case $H=K_4$ with $f=1$ gives the required partition, so $n\ge5$ and $H$ is not complete. By Corollary~\ref{cor:empty}, $P=\varnothing$. Every vertex lies on a specified cycle, since otherwise taking a single uncovered vertex as $P$ would increase the right-hand side of~\eqref{eq:aux} by $1/2$, contradicting Lemma~\ref{lem:aux}.

If $\alpha(H-e)=\alpha(H)$, the components of $H-e$ all attain equality as above. By minimality, their partitions together give the required partition of $H$, a contradiction. Thus every edge deletion increases $\alpha(H)$, and the proofs of Claims~1 and~2 apply unchanged.

Deleting $v$ and discarding the $s(v)$ specified cycles through $v$ changes the right-hand side of~\eqref{eq:aux} by $d_H(v)-s(v)-3$. Since $H-v$ is connected and $\alpha(H-v)\le\alpha(H)$, we have $d_H(v)-s(v)\le3$. Suppose that $d_H(v)-s(v)=3$ for some $v$. Then $H-v$ attains equality and $\alpha(H-v)=\alpha(H)=k$, say. By minimality, $H-v$ has a partition into $k$ copies of $K_4$, each containing a specified cycle.

Let $c$ count the edges between parts in $H-v$ and let $h$ count its specified cycles other than the $k$ cycles inside the parts. Substituting $4k$, $6k+c$ and $k+h$ for $n,m,f$ in the equality for $H-v$ gives $c-h=k-1$. A $K_4$ contains no two edge-disjoint $4$-cycles, so each of the $h$ cycles uses at least two edges between parts. Hence $2h\le c$ and $c\le2k-2$.

Let $S$ consist of the vertices having no neighbor outside their own part in $H-v$. Then $|S|\ge4k-2c\ge4$. Every vertex in $S$ is adjacent to $v$, since otherwise its neighborhood in $H$ would be a clique. A specified cycle $vxyzv$ cannot have both $x,z\in S$. Indeed, $x,y,z$ would lie in one part, and $xy,yz$ would both avoid its specified cycle. This is impossible since the two edges of a $K_4$ outside a $4$-cycle form a matching. Thus the $s(v)$ specified cycles through $v$ use disjoint pairs of edges at $v$, each pair accounting for at most one neighbor in $S$. It follows that
\[
 4\le |S|\le s(v)+\bigl(d_H(v)-2s(v)\bigr)=d_H(v)-s(v)=3,
\]
a contradiction.

We have proved that $d_H(v)-s(v)\le2$ for every $v$. As $s(v)\ge1$, the proof of Claim~3 now gives $V(H)=X\cup Y$ and $Z=\varnothing$. Thus Claims~1--3 all hold, contradicting equality in~\eqref{eq:aux}.
\end{proof}

\subsection{A bound in terms of odd cycle transversals}\label{sec:odd}

Lemma~\ref{lem:partition} describes the auxiliary graph $H$. To rule out even cycles in $G$ under equality in~\eqref{eq:sharp}, we also need the following bound on $\alpha(G)$.

An \emph{odd cycle transversal} is a set of vertices meeting every odd cycle. Write $\odd(G)$ for its minimum cardinality and recall that $\beta(G)=|E(G)|-|V(G)|+1$ for a connected graph $G$.

\begin{theorem}\label{thm:odd}
Let $G$ be a connected subcubic graph, and let $\beta=\beta(G)$ and $\tau=\odd(G)$. Then
\begin{equation}\label{eq:odd}
 \alpha(G)\ge \frac58\diss(G)-\frac14+\frac{\beta-2\tau}{4}
 \ge \frac58\diss(G)-\frac{1+\tau}{4}.
\end{equation}
For every positive integer $r$, both inequalities are attained simultaneously by connected triangle-free subcubic graphs of arbitrarily large girth with $\beta=\tau=r$.
\end{theorem}
\begin{proof}
Let $n=|V(G)|$. Deleting a minimum odd cycle transversal gives a bipartite graph on $n-\tau$ vertices. Taking a larger color class and using Lemma~\ref{lem:count}, we obtain
\[
 \alpha(G)\ge\frac{n-\tau}{2}
 \ge\frac{5\diss(G)-2+2\beta-4\tau}{8}.
\]
Choosing one endpoint of each edge outside a fixed spanning tree gives a set of at most $\beta$ vertices whose deletion leaves a forest. Hence $\tau\le\beta$, proving the second inequality.

For sharpness, fix $r\ge1$ and an odd integer $s\ge3$. Take $r$ disjoint cycles of length $3s$ and mark every third vertex of each cycle. Order the cycles linearly. Join each pair of consecutive cycles by a path of length three between marked vertices, using no marked vertex twice. At every unused marked vertex attach a pendant path of length two. All internal vertices of the joining paths and all new vertices of the pendant paths are distinct. Denote the resulting graph by $H_{r,s}$.

The graph $H_{r,s}$ is connected and subcubic. Since every edge outside the original cycles is a bridge, its only cycles are the $r$ vertex-disjoint odd cycles of length $3s$. Thus $\beta(H_{r,s})=\odd(H_{r,s})=r$, and $H_{r,s}$ has girth $3s$.
The added vertices form
\[
 q=(r-1)+\bigl(sr-2(r-1)\bigr)=(s-1)r+1
\]
disjoint adjacent pairs. Removing the marked vertices leaves a matching. Conversely, partition each cycle into $s$ triples of consecutive vertices. A dissociation set contains at most two vertices of each triple. Hence
\[
 \diss(H_{r,s})=2sr+2q=(4s-2)r+2.
\]
An independent set contains at most $(3s-1)/2$ vertices of each cycle and at most one vertex of each added pair. Therefore
\[
 \alpha(H_{r,s})\le\frac{(3s-1)r}{2}+q
 =\frac58\diss(H_{r,s})-\frac{1+r}{4}.
\]
Both lower bounds in~\eqref{eq:odd} coincide with this upper bound, and the girth $3s$ is unbounded for fixed $r$.
\end{proof}

\begin{corollary}\label{cor:odd}
Every connected subcubic graph $G$ with $\beta(G)\ge2\odd(G)$ satisfies~\eqref{eq:conj}. On the other hand, for any prescribed girth threshold, the difference $\frac58\diss(G)-\frac14-\alpha(G)$ is unbounded over connected subcubic graphs of girth at least that threshold.
\end{corollary}
\begin{proof}
The first assertion follows from Theorem~\ref{thm:odd}. For the second, choose an odd integer $s\ge3$ with $3s$ at least the given threshold and let $r$ tend to infinity. The difference for $H_{r,s}$ is $r/4$.
\end{proof}

\subsection{The cycle structure of extremal graphs}\label{sec:sharp-equality}

We now combine the $K_4$-partition in Lemma~\ref{lem:partition} with Theorem~\ref{thm:odd} to determine the cycles of a graph attaining equality in~\eqref{eq:sharp}.

\begin{lemma}\label{lem:cycles}
Let $G$ be a connected triangle-free subcubic graph attaining equality in~\eqref{eq:sharp}. Then for some integer $t\ge0$,
\[
 \diss(G)=12t+2,\qquad \alpha(G)=7t+1,\qquad |V(G)|=16t+2.
\]
For every maximum dissociation set $D$, the graph $G[D]$ is a disjoint union of edges and $V(G)\setminus D$ is an independent set of vertices of degree three. Moreover, $\odd(G)=\beta(G)=2t$, and the only cycles of $G$ are $2t$ pairwise vertex-disjoint $5$-cycles.
\end{lemma}
\begin{proof}
Write $n=|V(G)|$, $d=\diss(G)$, $\beta=\beta(G)$ and $\tau=\odd(G)$. Since $12\alpha(G)=7d-2$, we have $d\equiv2\pmod{12}$. Thus $d=12t+2$ and $\alpha(G)=7t+1$ for some integer $t\ge0$. If $t=0$, then $\alpha(G)=1$ and $d=2$, so triangle-freeness gives $G=K_2$. All assertions hold in this case.

Suppose $t\ge1$ and let $D$ be any maximum dissociation set. Put $R=V(G)\setminus D$ and use the notation of Section~\ref{sec:reduction}. By the equality conditions at the end of that section, $R$ is independent, all its vertices have degree three, and the associated triple $(H,\QQ,P)$ attains equality in Lemma~\ref{lem:aux}. Corollary~\ref{cor:empty} gives $P=\varnothing$, so $V(H)=R$ and $G[D]$ consists of $q=6t+1$ disjoint edges. The chain of inequalities in the proof of Theorem~\ref{thm:main} therefore gives
\[
 6t=6(\alpha(G)-q)\ge 6\alpha(H)\ge q-1=6t.
\]
Thus $\alpha(H)=t$.
By Lemma~\ref{lem:partition}, $|R|=4t$. Hence $n=d+4t=16t+2$. Since $D$ satisfies conditions~\textup{\ref{cond:matching}--\ref{cond:degree}} of Lemma~\ref{lem:count}, we have $5d=4n+2-2\beta$ and $\beta=2t$. By Theorem~\ref{thm:odd},
\[
 7t+1\ge\frac58(12t+2)-\frac14+\frac{\beta-2\tau}{4}.
\]
As $\tau\le\beta$, this yields $2t\le2\tau-\beta\le\beta=2t$, whence $\tau=\beta=2t$.

If $G$ contains an even cycle $C$, take an edge $e$ of $C$ and extend the path $C-e$ to a spanning tree $T$ of $G$. Delete one endpoint of each of the $\beta-1$ edges outside $T$ other than $e$. The remaining graph is a subgraph of $T+e$, whose only cycle is even. This gives $\tau\le\beta-1$, a contradiction.

Two distinct cycles cannot meet in just one vertex, since that vertex would have degree at least four. If distinct cycles $C,C'$ meet in at least two vertices, the common vertices divide $C'$ into paths. At least one of these paths contains an edge outside $C$ and hence meets $C$ only at its ends. Together with the two arcs of $C$ between its ends, it gives three internally disjoint paths with the same ends. Two have the same parity and together form an even cycle. Thus the cycles are vertex-disjoint. Deleting one edge of each leaves a spanning tree, so there are exactly $\beta=2t$ cycles.

Each cycle has length at least five and contains at least two vertices of $R$, since no three consecutive vertices can lie in $D$. As $|R|=4t$ and the $2t$ cycles are disjoint, each contains exactly two vertices of $R$. Each arc between these two vertices has at most two internal vertices, so the cycle has length at most six. Being odd, it has length five.
\end{proof}

\subsection{The characterization of extremal graphs}\label{sec:characterization}

It remains to determine how the $2t$ pentagons in Lemma~\ref{lem:cycles} are paired. We reverse the construction in Section~\ref{sec:reduction} by tracing the diagonals of the specified $4$-cycles in the $K_4$-partition back to $G[D]$.

\begin{proof}[Proof of Theorem~\ref{thm:classification}]
\emph{Necessity.}
Assume equality in~\eqref{eq:sharp}. For $t=0$ we have $G=K_2\in\mathcal E$. For $t\ge1$ retain the notation of Lemma~\ref{lem:cycles} and its proof, and put $M=E(G[D])$. By Lemma~\ref{lem:partition}, partition $R$ into $t$ sets inducing copies of $K_4$ in $H$, each with a specified cycle.

Fix one part. Its specified cycle arose from an edge $e=w_1w_2\in M$ with $A_e=\{x_1,y_1\}$ and $B_e=\{x_2,y_2\}$. Both diagonals $x_1y_1,x_2y_2$ lie in $H$. Since $G[R]$ is edgeless, they were added when processing other edges of $M$.

For $i\in\{1,2\}$, let $f\in M$ be the edge that first supplied $x_iy_i$. If $A_f$ or $B_f$ were empty, $x_i$ and $y_i$ would have a common neighbor in $G$ other than $w_i$. This would give a $4$-cycle through $w_i$, contrary to Lemma~\ref{lem:cycles}. Hence we may label the endpoints of $f=a_ib_i$ so that $G$ contains the path $x_ia_ib_iy_i$. Together with $x_iw_iy_i$ it forms a $5$-cycle.

The $2t$ cycles so obtained meet $R$ in distinct pairs $\{x_i,y_i\}$. By Lemma~\ref{lem:cycles}, they are vertex-disjoint and exhaust all cycles of $G$. In each part, the edge $w_1w_2$ joins the two $5$-cycles to form a pair of pentagons as in Figure~\ref{fig:pair}.

Each pair uses three edges of $M$, namely $w_1w_2$, $a_1b_1$ and $a_2b_2$. The remaining $3t+1$ edges of $M$ form disjoint copies of $K_2$ off the cycles. Every edge between pieces has exactly one endpoint in $R$, since $R$ is independent and we have accounted for all edges of $G[D]$. Each vertex of $R$ has two neighbors on its cycle. Its third neighbor lies outside the pair, as an extra edge within it would create another cycle. Since each $w_i$ has degree three within its pair, this neighbor is an $a_i$ or $b_i$ of another pair or an endpoint of a remaining $K_2$.

Since every cycle of $G$ lies within a pair, every edge between pieces is a bridge. Contracting each pair and each remaining $K_2$ to a single vertex therefore gives a tree. Orient each edge away from the piece containing its endpoint in $R$. Each pair has four outgoing edges, one at each attachment vertex, and each $K_2$ is a sink. Each of $a_i$ and $b_i$ receives at most one edge, and each endpoint of a $K_2$ receives at most two. Thus $G\in\mathcal E$.

\smallskip\noindent
\emph{Sufficiency.}
Let $G\in\mathcal E$ be constructed from an oriented tree $T$ with $t$ vertices of outdegree four and $s$ sinks. The attachment rules give $\Delta(G)\le3$. Since $T$ is a tree, $G$ is connected and every edge between pieces is a bridge, so $G$ is triangle-free. Counting the arcs gives $4t=t+s-1$, whence $s=3t+1$ and $|V(G)|=10t+2s=16t+2$.

A dissociation set meets each $5$-cycle in at most three vertices. Omitting the attachment vertices leaves $3t+s$ disjoint edges, so $\diss(G)=6t+2s=12t+2$. Hence a maximum dissociation set $D$ contains both vertices of each $K_2$ corresponding to a sink and three vertices of each pentagon. Process $T$ in reverse topological order, starting with the sinks. At each pair, the far end of every outgoing edge already lies in $D$ with a neighbor in its piece. Thus $D$ omits all four attachment vertices and contains the other six. These induce three disjoint edges and include the ends of all incoming edges at the pair. This proves uniqueness by induction.

An independent set has size at most $4t+s$. Root the underlying tree of $T$ arbitrarily. In each nonroot piece avoid the endpoint of the edge to its parent. In a $K_2$ take the other endpoint. In a pair, the two disjoint independent sets $\{x_1,b_1,x_2,b_2\}$ and $\{y_1,a_1,y_2,a_2\}$ allow us to take four vertices while avoiding any one prescribed vertex. There is no restriction at the root. Hence $\alpha(G)=4t+s=7t+1$, giving equality in~\eqref{eq:sharp}.
\end{proof}

\section{Further results}\label{sec:further}

\subsection{Recognition and small examples}
We can recognize graphs in $\mathcal E$ without finding a maximum dissociation set. Given a connected triangle-free subcubic graph $G$, delete its bridges. Check that each nontrivial component is a $5$-cycle and that the vertices off these cycles induce a disjoint union of edges in $G$. Form the forest on the cycles in which two are adjacent if a bridge joins them directly. The edges $w_1w_2$ must form a perfect matching of this forest. It is unique if it exists, since each leaf must be matched to its neighbor. Repeatedly delete such pairs, rejecting if an isolated vertex remains.

The matched bridges determine the $w_i$ and hence the attachment vertices. Check that each attachment vertex has degree three and that every edge between pieces has exactly one endpoint of this type. These conditions suffice by the contraction in the proof of Theorem~\ref{thm:classification}. A depth-first search for bridges and a queue of leaves give a linear-time test.

\begin{figure}[H]
\centering
\begin{tikzpicture}[x=.81cm,y=.81cm,
  gedge/.style={draw=ink,line width=.6pt},
  gjoin/.style={draw=copper,line width=1.05pt},
  gpoint/.style={draw=teal,fill=teal,circle,inner sep=0pt,minimum size=3.45pt,line width=.55pt},
  gmark/.style={draw=ink,fill=white,circle,inner sep=0pt,minimum size=3.55pt},font=\small]
\foreach \j/\dx in {1/0,2/5.65,3/10.8}{
 \begin{scope}[shift={(\dx,0)}]
 \ifnum\j=1
   \draw[gjoin] (0,1.27)--(0,-1.50);
 \else
   \draw[gjoin] (0,1.27)--(0,-1.27);
   \ifnum\j=2
     \draw[gedge] (0,0)--(.78,0);
     \node[gpoint] at (0,0) {};
     \node[gpoint] at (.78,0) {};
   \else
     \draw[gedge] (0,.39)--(0,-.39);
     \node[gpoint] at (0,.39) {};
     \node[gpoint] at (0,-.39) {};
   \fi
 \fi
 \foreach \h in {1,-1}{
   \def\shiftpair{0}
   \ifnum\j=1\relax
     \ifnum\h=-1\relax\def\shiftpair{.76}\fi
   \fi
   \begin{scope}[shift={(\shiftpair,1.88*\h)}]
   \draw[gedge] (.57,0)--(1.17,0);
   \foreach \k in {-1,1}{
     \begin{scope}[shift={(.87,0)},xscale=\k]
       \draw[gedge] (.3,0)--(.87,.61)--(1.63,.38)--(1.63,-.38)--(.87,-.61)--cycle;
       \node[gpoint] at (.3,0) {};
       \foreach \s in {-1,1}{
         \node[gpoint] at (1.63,.38*\s) {};
         \def\pend{0}
         \ifnum\k=1\relax\def\pend{1}\fi
         \ifnum\s=\h\relax\def\pend{1}\fi
         \ifnum\j=1\relax
           \ifnum\h=-1\relax\def\pend{1}\fi
         \fi
         \ifnum\pend=1
           \draw[gedge] (.87,.61*\s)--(.87,1.61*\s);
           \node[gpoint] at (.87,1.11*\s) {};
           \node[gpoint] at (.87,1.61*\s) {};
         \fi
         \node[gmark] at (.87,.61*\s) {};
       }
     \end{scope}
   }
   \end{scope}
 }
 \end{scope}
}
\node at (1.25,-3.96) {(a) Direct edge};
\node at (6.52,-3.96) {(b) Same endpoint};
\node at (11.67,-3.96) {(c) Different endpoints};
\end{tikzpicture}
\caption{The three extremal graphs of order $34$. The filled vertices form the unique maximum dissociation set. The graph in (c) is $G_2$ from Figure~\ref{fig:chain}.}
\label{fig:three}
\end{figure}
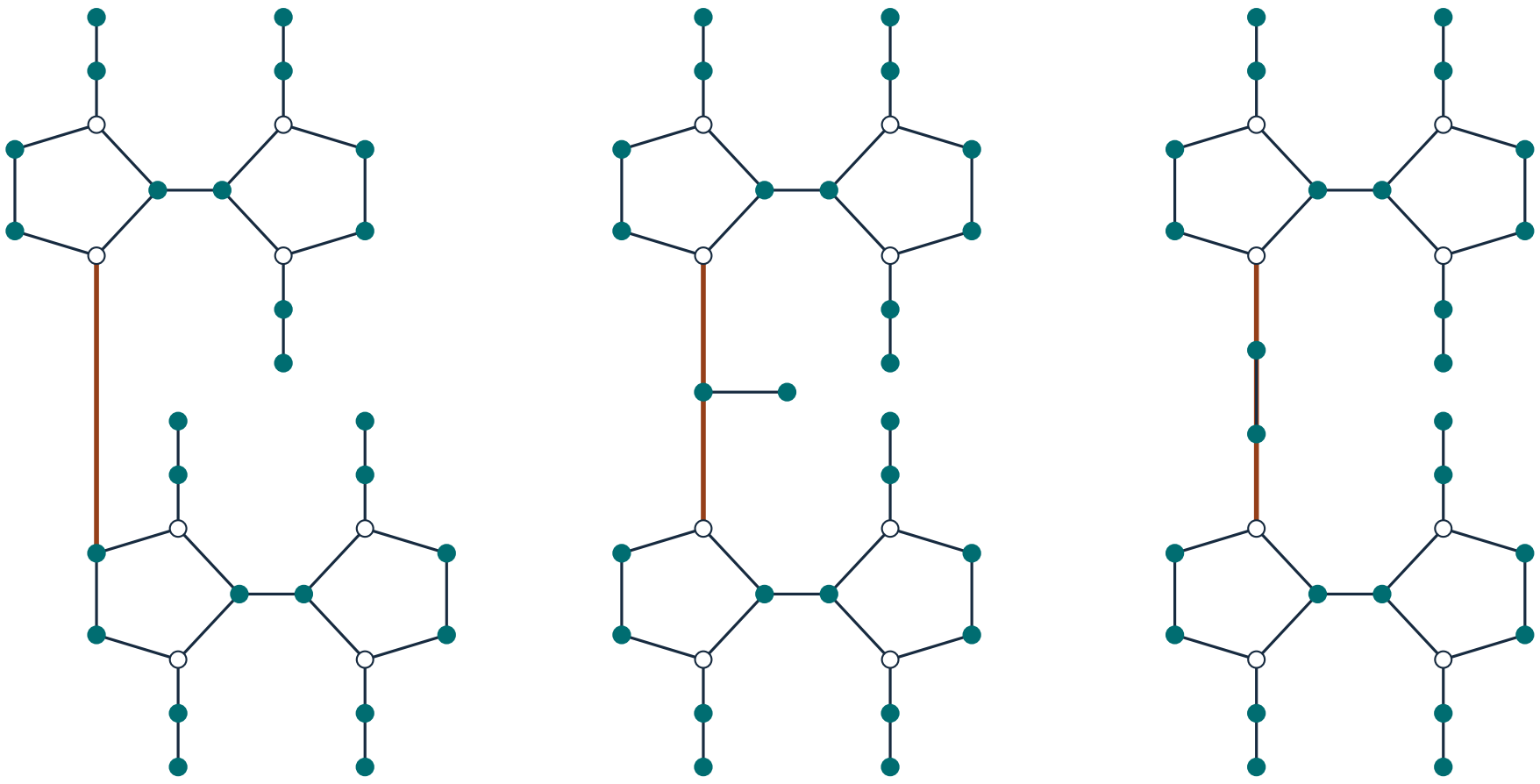

\needspace{25\baselineskip}
For $t=1$ we obtain only $G_1$ of Proposition~\ref{prop:sharp}. For $t=2$ the two nonsinks are adjacent or have a common sink, since no two sinks are adjacent. In the latter case the two arcs enter the same or different endpoints of the corresponding $K_2$. All other sinks are leaves. By symmetry, this gives exactly the three graphs in Figure~\ref{fig:three}. The first has three bridges joining cycles directly. The other two have two such bridges and differ in their numbers of leaves.

\FloatBarrier

\subsection{Two bounds for triangle-free cubic graphs}

We return to the second and third bounds in~\eqref{bounds}. Their right-hand sides agree when $\diss(G)=8$, giving $\alpha(G)\ge5$. For connected triangle-free cubic graphs, equality in either bound forces these two parameter values and determines the graph.

Define a graph $W$ on four vertices $x_i$, the endpoints of four disjoint edges $u_iv_i$ ($i\in\mathbb Z_4$), and the endpoints of one more edge $yz$, all distinct. Put $h_i=y$ for even $i$ and $h_i=z$ for odd $i$. For each $i$ add the edges
\[
 u_ix_i,\qquad u_ih_i,\qquad v_ix_{i+2},\qquad v_ix_{i+3},
\]
with indices taken modulo four. The graph $W$ is connected, triangle-free and cubic.

\begin{theorem}\label{thm:cubic}
For a connected triangle-free cubic graph $G$, the following are equivalent.
\begin{enumerate}
\item[$\mathrm{(i)}$] $\alpha(G)=\frac58\diss(G)$.
\item[$\mathrm{(ii)}$] $\alpha(G)=\frac{33}{52}\diss(G)-\frac1{13}$.
\item[$\mathrm{(iii)}$] $G\cong W$.
\end{enumerate}
Consequently, the nonempty triangle-free cubic graphs attaining equality in the second bound in~\eqref{bounds} are precisely the disjoint unions of copies of $W$.
\end{theorem}
\begin{proof}
Write $n=|V(G)|$, $d=\diss(G)$ and $\alpha=\alpha(G)$. By Theorem~11 of Cames van Batenburg, Goedgebeur and Joret~\cite{wc2020}, we have $30\alpha\ge11n-2$ except for two graphs of order $14$ with independence number five. Since $n\ge3d-2\alpha$ by~\cite{bock2023}, outside these two exceptions we obtain
\[
 30\alpha\ge 11(3d-2\alpha)-2,\qquad
 52\alpha\ge33d-2>33d-4.
\]
Thus (ii) holds only for an exceptional graph. If (i) holds, substituting $\alpha=5d/8$ into $52\alpha\ge33d-4$ gives $d\le8$. Since $8$ divides $d$, we have $d=8$ and $\alpha=5$, so (ii) holds as well. For either exceptional graph, (i) and (ii) are both equivalent to $d=8$. We identify the two exceptions by computing their two parameters.

\smallskip
\noindent\emph{The generalized Petersen graph $P(7,2)$.}
Its edges are $u_iu_{i+1}$, $v_iv_{i+2}$ and $u_iv_i$, with indices modulo seven. This is a connected triangle-free cubic graph. An independent set has at most three vertices on each of the two $7$-cycles. If it contains three outer vertices, we may assume by rotation that they are $u_0,u_2,u_4$. The remaining inner candidates induce the path $v_6v_1v_3v_5$, so at most two of them can be chosen. The set $\{u_0,u_2,u_4,v_1,v_5\}$ shows that the independence number is five.

Suppose that $D$ is a dissociation set of size eight in $P(7,2)$ and that the subgraph induced by $D$ has $p$ isolated vertices. Counting edges between $D$ and its complement from both sides gives
\[
 24-(8-p)=18-2|E(P(7,2)-D)|.
\]
Hence the six remaining vertices induce $1-p/2$ edges. If $p>0$, they are independent, a contradiction. Thus $D$ induces four disjoint edges. On each $7$-cycle every three consecutive vertices contain at most two members of $D$. Summing over the seven triples shows that at most four vertices belong to $D$, so exactly four belong to $D$ on each cycle.

The two sets of four indices intersect, so $D$ contains both ends of at least one spoke $u_iv_i$. The number of such spokes is even, since the remaining selected vertices on each cycle are paired along that cycle. Each cycle contains a selected edge, since four vertices cannot be independent on a $7$-cycle. Hence there are exactly two such spokes. On each cycle the four selected vertices induce one edge and two isolated vertices, giving the cyclic pattern $1101010$ up to rotation. The two isolated vertices on each cycle are the ends of the two selected spokes. Their indices differ by $\pm2$ on the outer cycle and by $\pm4$ on the inner cycle, which is impossible modulo seven. Thus no such $D$ exists. The set $\{u_0,u_1,u_3,u_4,v_2,v_5,v_6\}$ is a dissociation set, so $\diss(P(7,2))=7$.

\smallskip
\noindent\emph{The graph $W$.}
The vertices $u_i,v_i$ induce four disjoint edges. Since $\beta(W)=8$, Lemma~\ref{lem:count} gives $5\diss(W)\le42$, whence $\diss(W)=8$.

Let $I$ be an independent set in $W$. Put $a=|I\cap\{x_0,x_1,x_2,x_3\}|$ and $b=|I\cap\{y,z\}|\le1$. Call an edge $u_iv_i$ blocked if both ends have a neighbor in $I\cap\{x_0,x_1,x_2,x_3,y,z\}$. We claim that at least $a+b-1$ of the four edges are blocked.

If $a\ge3$, then for each $x_i\in I$ at least one of $x_{i+2},x_{i+3}$ lies in $I$, blocking $u_iv_i$. If $a=2$, we may choose $x_i\in I$ so that the other chosen vertex is $x_{i+2}$ or $x_{i+3}$, again blocking $u_iv_i$. If $a=1$, let $x_i$ be the chosen vertex. In either of the last two cases, when $b=1$, precisely one index $j\in\{i+1,i+2\}$ satisfies $h_j\in I$. Since $v_j$ is adjacent to $x_i$, the edge $u_jv_j$ is blocked and $j\ne i$. The claim follows, including the trivial case $a=0$.

It follows that $|I|\le a+b+4-(a+b-1)=5$. The four vertices $x_i$ together with $y$ attain this bound. Thus $\alpha(W)=5$.

Both graphs have order $14$ and satisfy $30\alpha=150<11\cdot14-2$. Their dissociation numbers differ, so they are precisely the two exceptions in Theorem~11 of~\cite{wc2020}. Only $W$ has dissociation number eight, which proves the equivalence. The final assertion follows by additivity of both parameters over components.
\end{proof}

\section{Concluding remarks}\label{sec:remarks}
The optimal coefficient drops from $5/8$ for connected bipartite subcubic graphs to $7/12$ for connected triangle-free subcubic graphs. By Theorem~\ref{thm:classification}, every connected triangle-free subcubic graph other than $K_2$ that attains equality in~\eqref{eq:sharp} contains a $5$-cycle.

Can we recover~\eqref{eq:conj} by excluding short cycles? Even a single odd cycle of length greater than five can prevent~\eqref{eq:conj} from holding. For example, $H_{1,3}$ is a $9$-cycle with a pendant path of length two at every third vertex. It has order $15$, independence number $7$ and dissociation number $12$. Corollary~\ref{cor:odd} shows that imposing a lower bound on the girth cannot restore~\eqref{eq:conj}.

How large can $a$ be in a bound $\alpha(G)\ge a\,\diss(G)-b$ for connected subcubic graphs of girth at least six, with $b$ independent of $G$? The value $a=7/12$ is admissible by Theorem~\ref{thm:main}. The graphs $H_{r,3}$ have girth nine, $\alpha(H_{r,3})=6r+1$ and $\diss(H_{r,3})=10r+2$, so letting $r$ tend to infinity gives $a\le3/5$. Can one take $a=3/5$?

Which graphs attain equality in the last bound in~\eqref{bounds}? In particular, which planar triangle-free cubic graphs satisfy $\alpha(G)=\frac9{14}\diss(G)$?

\end{document}